\documentclass[12pt]{amsart}
\usepackage[T1]{fontenc}
\usepackage{lmodern}
\usepackage{amsmath,amssymb,amsthm,mathtools,mathrsfs}
\usepackage{booktabs}
\usepackage[shortlabels]{enumitem}
\usepackage[margin=1.08in]{geometry}
\usepackage{microtype}
\usepackage{xcolor}
\usepackage[colorlinks=true,linkcolor=blue,citecolor=blue,urlcolor=blue
]{hyperref}
\newcommand{\sttag}[1]{\href{https://stacks.math.columbia.edu/tag/#1}{#1}}  
\hypersetup{
  pdftitle={Piecewise polynomiality of Chern degree and cohomological rank functions},
  pdfauthor={Songsong Huang, Zhi Jiang, Mart\'i Lahoz, Xin Yang},
  bookmarksdepth=2
}
\numberwithin{equation}{section}

\newtheorem{theorem}{Theorem}[section]
\newtheorem{proposition}[theorem]{Proposition}
\newtheorem{lemma}[theorem]{Lemma}
\newtheorem{corollary}[theorem]{Corollary}

\newtheorem{remark}[theorem]{Remark}

\newcommand{\Db}{D^{\mathrm b}}
\newcommand{\OO}{\mathcal O}
\DeclareMathOperator{\Coh}{Coh}
\DeclareMathOperator{\ch}{ch}
\DeclareMathOperator{\chd}{chd}
\DeclareMathOperator{\rk}{rk}
\DeclareMathOperator{\Sym}{Sym}
\DeclareMathOperator{\Pic}{Pic}
\DeclareMathOperator{\Disc}{Disc}
\newcommand{\R}{\mathbb R}
\newcommand{\Q}{\mathbb Q}
\newcommand{\Z}{\mathbb Z}

\title[Chern degrees and cohomological ranks]
{Piecewise polynomiality of Chern degree and cohomological rank functions}

\author[S. Huang]{Songsong Huang}
\address{\rm Shanghai Center for Mathematical Sciences, Fudan University, Shanghai 200438, China}
\email{sshuang22@m.fudan.edu.cn}

\author[Z. Jiang]{Zhi Jiang}
\address{\rm Shanghai Center for Mathematical Sciences, Fudan University, Shanghai 200438, China}
\email{zhijiang@fudan.edu.cn}

\author[M. Lahoz]{Mart\'i Lahoz}
\address{\rm Departament de Matem\`atiques i Inform\`atica, Universitat de Barcelona, Gran Via de les Corts Catalanes, 585, 08007 Barcelona, Spain. Centre de Recerca Matem\`atica, Edifici C, Campus Bellaterra, 08193 Bellaterra, Spain}
\email{marti.lahoz@ub.edu}

\author[X. Yang]{Xin Yang}
\address{\rm Shanghai Center for Mathematical Sciences, Fudan University, Shanghai 200438, China}
\email{23110840016@m.fudan.edu.cn}

\thanks{S.~Huang, Z.~Jiang and X.~Yang are supported by the Foundation for Innovative Research Groups of the National Natural Science Foundation of China (No.~12121001). Z.~Jiang is also supported by the National Natural Science Foundation of China (No.~12371044), the Shanghai Leading Talent Program of Eastern Talent Plan, and the Natural Science Foundation of Shanghai (No.~23ZR1404000).}
\thanks{M.~Lahoz acknowledges financial support from the Spanish State Research Agency (PID2023-147642NB-I00) and the Govern de Catalunya (2025 SGR 00605).}

\date{}

\begin{document}
\raggedbottom
\begin{abstract}
We prove that the Chern degree functions of a bounded coherent complex on a smooth polarized projective surface are piecewise polynomial with finitely many critical points. On a polarized abelian surface over any field, the number of distinct critical points across all cohomological rank functions of a complex $E$ is at most $\dim\operatorname{Ext}^1(E,E)$. This bound is sharp. We also give an effective bound on the number of critical points of Chern degree functions. Piecewise polynomiality can fail on higher-dimensional abelian varieties. On the Jacobian of a smooth complex plane quartic, we construct a sheaf $G$ whose first cohomological rank function has infinitely many rational critical points accumulating at its $\operatorname{IT}(0)$-threshold $(\sqrt{13}-3)/2$.
\end{abstract}
\maketitle
\setcounter{tocdepth}{1}
\tableofcontents

\section{Introduction}

The cohomological rank functions introduced by Jiang and Pareschi measure how the generic cohomology of a complex varies with a real multiple of a polarization. Jiang and Pareschi proved that, in characteristic zero, each such function agrees locally with a polynomial on each side of every rational number. They asked whether the same holds at irrational numbers and whether the set of critical points is finite \cite[Corollary~2.6, Remark~2.8 and \S4]{JiangPareschi:CohomologicalRankFunctions}. We study these questions on surfaces and give a counterexample in dimension three.

Let $(A,L)$ be a polarized abelian variety of dimension $g$ over a field $K$. Write $\Db(A)$ for the bounded derived category of coherent sheaves on $A$. For $F\in\Db(A)$, $k\in\Z$ and $x=a/b\in\Q$ with $b>0$, the \emph{cohomological rank function} is defined by
\begin{equation*}
 h^k_{F,L}(x)=\frac{1}{b^{2g}}\dim_{\overline K}
 \mathbb H^k\!\left(A_{\overline K},[b]^*F_{\overline K}
 \otimes L_{\overline K}^{ab}\otimes P_\eta\right),
\end{equation*}
where $[b]$ denotes multiplication by $b$ and $P_\eta$ is the algebraically trivial line bundle corresponding to a general point $\eta\in\widehat A_{\overline K}$. The value is independent of how $x$ is written as a fraction (see Subsection~\ref{subsec:ranks}). In Proposition~\ref{prop:semiconvexitat}, we prove that $h^k_{F,L}$ extends uniquely to a continuous function on $\R$ over any base field $K$.

Following \cite[\S4]{JiangPareschi:CohomologicalRankFunctions} and \cite[\S5.2]{LahozRojas:ChernDegree}, we call $x$ a \emph{critical point} if there is no neighborhood of $x$ on which the function is smooth. For the rank and degree functions considered here, this means precisely that the function is not locally polynomial at that point. Indeed, the one-sided formulas at rational points give polynomials of uniformly bounded degree on a dense open set. On any interval of smoothness, the derivative of the next higher order therefore vanishes everywhere. A function is \emph{piecewise polynomial} if it is polynomial on each interval of a locally finite subdivision.

Two recent preprints settle the finiteness question for cohomological rank functions on abelian surfaces. Over an arbitrary algebraically closed field, Polishchuk constructs boundary $t$-structures from semihomogeneous bundles and proves that each rank function has only finitely many polynomial pieces, all of degree at most two \cite[Proposition~4.4 and Corollary~4.6]{Polishchuk:BoundaryTStructures}. Independently, over an algebraically closed field of characteristic zero, Lahoz constructs limiting Harder--Narasimhan filtrations at irrational parameters and proves piecewise polynomiality, bounding the total number of distinct critical points across all degrees by $e^2/4+e$, where $e=\dim\operatorname{Ext}^1(E,E)$ \cite[Theorems~A and~B, Corollary~D and Conventions]{Lahoz:PiecewisePolynomial}.

On a smooth polarized projective surface $(X,L)$, Lahoz and Rojas defined the Chern degree functions $\chd^k_{E,L}$ by means of tilted Harder--Narasimhan filtrations. They established continuity and one-sided polynomiality at rational points \cite[Theorem~A]{LahozRojas:ChernDegree}. Under the same hypotheses, we prove global piecewise polynomiality.

\begin{theorem}\label{thm:surface}
Let $(X,L)$ be a smooth polarized projective surface over an algebraically closed field. In positive characteristic assume that $X$ is neither of general type nor quasi-elliptic of Kodaira dimension one. For each $E\in\Db(X)$ and $k\in\Z$, the function $\chd^k_{E,L}$ has finitely many critical points and agrees with a polynomial of degree at most two on each complementary interval.
\end{theorem}

Every critical point of $\chd^k_{E,L}$ is a rational number or a quadratic irrational, and $\chd^k_{E,L}$ is not differentiable at its irrational critical points (Remark~\ref{rem:quadratics}).
On abelian surfaces over $\mathbb C$ this was proved in \cite[Theorem~A(b)]{Lahoz:PiecewisePolynomial}.

The proof uses two properties of $f=\chd^k_{E,L}$. First, $f(x)+Cx^2/2$ is convex for some nonnegative integer $C$ (Corollary~\ref{cor:semiconvex}). Second, on each side of every rational number, $f$ agrees locally with a polynomial in $\tfrac12\Z[x]$ of degree at most two (Theorem~\ref{thm:LR-input}).
Theorem~\ref{thm:rigidity} shows that these two properties rule out the accumulation of critical points. The key observation is that the discriminants of differences between the local polynomials lie in a discrete set. Near a hypothetical accumulation point, convexity first forces successive pieces of minimum curvature to meet tangentially. Comparing pieces on opposite sides of the point then contradicts the discreteness of the discriminants. The common denominator is essential (Remark~\ref{rem:denominador}).

On abelian surfaces, Chern degree functions agree with cohomological rank functions by \cite[Theorem~D]{LahozRojas:ChernDegree}. Passing to an algebraic closure thus recover the piecewise polynomiality of cohomological rank functions on abelian surfaces over an arbitrary field. 
\begin{corollary}\label{cor:piecewise-poly}
    Let $(A,L)$ be a polarized abelian surface over a field $K$ and let $E\in\Db(A)$. Then for any $k\in\Z$, the $k$-th cohomological rank function $h^k_{E,L}$ is piecewise polynomial of degree at most two with finitely many critical points.
\end{corollary}

For a fixed bounded complex, only finitely many nontrivial cohomological degrees can occur, and we count distinct critical points across all these degrees. As in Lahoz's proof of \cite[Corollary~D]{Lahoz:PiecewisePolynomial}, Mukai's inequality controls the length of a chain of Harder--Narasimhan truncations. We count changes in these truncations at positive height. As the parameter increases, the phase of a semistable factor can cross a half-integer in only one direction. Comparing the resulting truncations with ordinary cohomological truncations gives an estimate that telescopes over the cohomological degrees. This sharply improves the upper bound in \cite[Corollary~D]{Lahoz:PiecewisePolynomial}.

\begin{theorem}[Sharp bound on abelian surfaces]\label{thm:sharp-bound}
Let $(A,L)$ be a polarized abelian surface over a field $K$, and let $E\in\Db(A)$. Write $S_E$ for the union of the critical sets of the functions $h^k_{E,L}$ over all $k\in\Z$. Each function is a polynomial of degree at most two on every component of $\R\setminus S_E$, and
\begin{equation*}
    |S_E|\le\dim_K\operatorname{Ext}^1_A(E,E).
\end{equation*}
Over each field $K$ and for every $n\ge1$, there are examples in which all $2n=\dim_K\operatorname{Ext}^1_A(E,E)$ distinct critical points already occur in $h^1_{E,L}$.
\end{theorem}

For the surfaces of Theorem~\ref{thm:surface}, no bound in terms of $\dim\operatorname{Ext}^1(E,E)$ alone holds in general. On $\mathbb P^2$, for instance, the bundle $\bigoplus_{j=1}^n\OO_{\mathbb P^2}(j)$ is rigid, yet its function $\chd^0$ has $n$ critical points (Remark~\ref{rem:P2}). To obtain an effective bound, we use presentations of the cohomology sheaves of $E$ and of its derived dual.

\begin{theorem}[Effective bound]\label{thm:fita-intro}
Let $(X,L)$ be as in Theorem~\ref{thm:surface}, let $E\in\Db(X)$ and put $\ell=L^2$.
Choose integers $n_+,n_-$ with $-n_-<n_+$. Suppose that each nonzero cohomology sheaf $F$ of $E$ admits a presentation
\begin{equation*}
 \OO_X(-n_1L)^{\oplus m_1}\longrightarrow\OO_X(-n_0L)^{\oplus m_0}\longrightarrow F\longrightarrow0
 \qquad\text{with }n_0,n_1\le n_+,
\end{equation*}
and that each nonzero cohomology sheaf of $\mathbf R\mathcal H\!om_X(E,\OO_X)$ has such a presentation with $n_0,n_1\le n_-$. Then all the critical points of the functions $\chd^k_{E,L}$, $k\in\Z$, lie in $[-n_-,n_+]$, and the number of distinct critical points is at most
\begin{equation*}
 2\bigl(d_E+\ell r_E\,(n_++n_-)\bigr)^2+2,
\end{equation*}
where $r_E$ is the sum of the ranks of the cohomology sheaves of $E$ and $d_E$ is the sum of the degrees $L\cdot c_1$ of their torsion subsheaves.
\end{theorem}

Such integers exist by ampleness. When $L$ is very ample, one may use Castelnuovo--Mumford regularity to choose them (Remark~\ref{rem:interval}).
For a torsion sheaf $T$ the bound improves to $2(L\cdot c_1(T))^2$, independently of the choice of presentations (Proposition~\ref{prop:count}).
The key estimate is Lemma~\ref{lem:count}, which bounds the number of critical points of a convex piecewise quadratic function in terms of the variation of its derivative.

We also construct an example showing the failure of global piecewise polynomiality of cohomological rank functions in higher dimensions. Let $C$ be a smooth complex plane quartic and choose a theta characteristic $\kappa$ on $C$. The map $D\mapsto\OO_C(D)\otimes\kappa^{-1}$ identifies $Y=\Sym^2(C)$ with a smooth theta divisor $\Theta$ in the Jacobian $A=J(C)$. Write $i:Y\hookrightarrow A$ for this inclusion and put $L=\OO_A(\Theta)$. For $p\in C$, let $E_p=p+C\subset Y$ and write $K_Y$ for the canonical divisor of $Y$.

\begin{theorem}\label{thm:jacobian}
Let $G=i_*\OO_Y(5K_Y-6E_p)$, and put $h=h^1_{G,L}$. Define
\begin{equation*}
 x_0=0,\qquad x_{n+1}=\frac{x_n+3}{3x_n+10}\quad(n\ge0).
\end{equation*}
At each $x_n$ the function $h$ is of class $C^2$ and has no third derivative. The points $x_n$ are rational and increase to $\xi=(\sqrt{13}-3)/2$. In particular, $h$ has infinitely many critical points and has no left-sided polynomial germ at $\xi$. Moreover, $\xi$ is the \emph{$\operatorname{IT}(0)$-threshold} of $G$ in the sense of Jiang and Pareschi \cite[\S~5]{JiangPareschi:CohomologicalRankFunctions}. More precisely,
\begin{equation*}
    \xi=\inf\{s\in\mathbb{Q}\mid G\langle sL\rangle\text{ is }\operatorname{IT}(0)\}.
\end{equation*}
\end{theorem}

The recurrence comes from two symmetries of $h$. Duality on the theta divisor gives the reflection $x\mapsto-3-x$, and the Fourier--Mukai transform gives a second M\"obius transformation. Their composite is a hyperbolic action induced by an element of $\mathrm{SL}_2(\Z)$, and carries the critical point $0$ of $h$ along the orbit $(x_n)$ towards its fixed point $\xi$ (Subsection~\ref{subsec:dynamics}).

\begin{corollary}\label{cor:dimension}
For every $g>3$, there exists a polarized complex abelian $g$-fold carrying a coherent sheaf whose first cohomological rank function equals $h$ and hence fails to be globally piecewise polynomial.
\end{corollary}

\subsection*{Relation with \texorpdfstring{\cite{Lahoz:PiecewisePolynomial} and \cite{Polishchuk:BoundaryTStructures}}{Lahoz and Polishchuk}}
On abelian surfaces, Polishchuk associates a $t$-structure to each irrational parameter, while Lahoz constructs a limiting Harder--Narasimhan filtration. Both approaches use Mukai's lemma and the absence of nonzero rigid objects on abelian surfaces.
Our proof of Theorem~\ref{thm:surface} uses only semiconvexity and the arithmetic of the polynomial germs at rational points. It applies to other surfaces as well, although it does not recover the description of the objects responsible for the critical points given in \cite[Theorem~C]{Lahoz:PiecewisePolynomial}.

Lemma~\ref{lem:hn-maximum}, the passage to $\alpha=0$ in Proposition~\ref{prop:boundary-convergence}, as well as Mukai's lemma and the comparison of truncations in Subsection~\ref{subsec:sharp}, are based on \cite[Lemmas~3.1, 1.6, 2.2 and~6.4]{Lahoz:PiecewisePolynomial}.
The key difference in Subsection~\ref{subsec:sharp} is that we count changes in the truncations at positive height, where phases cross half-integers in only one direction (Lemma~\ref{lem:phase-crossing}).

\subsection*{Structure of the paper}
Section~\ref{sec:chern} reviews stability conditions on surfaces, Chern degree functions and cohomological rank functions.
In Section~\ref{sec:semiconvex}, we deform the stability condition to obtain a uniform estimate. Passing to the boundary then derives the semiconvexity of Chern degree functions.
In Section~\ref{sec:rigidity} we combine semiconvexity with the discreteness of the quadratic coefficients to rule out the accumulation of critical points on surfaces, thus proving Theorem~\ref{thm:surface}.
Section~\ref{sec:bound} gives two bounds. Subsection~\ref{subsec:sharp} proves the sharp bound on abelian surfaces (Theorem~\ref{thm:sharp-bound}). Subsection~\ref{subsec:effective} uses the convex functions of Section~\ref{sec:semiconvex} to prove the effective bound on surfaces (Theorem~\ref{thm:fita-intro}).

Section~\ref{sec:counterexample} presents counterexample in detail. At each $x_n$, the two adjacent polynomial pieces of the first cohomological rank function of $G$ differ by a cubic with a triple zero there. Subsection~\ref{subsec:theta} uses the involution on $\Theta$ to study the line bundle defining $G$. Subsection~\ref{subsec:transform} identifies the Fourier--Mukai transform of $G$ as a shift of a rank-two reflexive sheaf and computes its Chern character. Subsection~\ref{subsec:dynamics} employs duality on the theta divisor and Serre duality for the rank-two sheaf to yield a functional equation for $h$ that propagates the cubic difference at zero along $(x_n)$. In Subsection~\ref{subsec:jac-consequences}, we deduce that the continuous rank functions of Barja, Pardini and Stoppino need not be piecewise polynomial, and that Polishchuk's limiting preaisles need not be aisles of $t$-structures.
Finally, Appendix~\ref{sec:appendix} proves continuity and semiconvexity of cohomological rank functions on polarized abelian varieties of arbitrary dimension over any field, without using stability conditions.

\subsection*{AI Disclosure}
ChatGPT-6.3 Astra was used to assist with exploratory computations in the search for counterexamples and interactive feedback on the manuscript. The paper has been completely written by the authors.

\section{Preliminaries}\label{sec:chern}

We write $H^j(E)$ for the ordinary cohomology sheaves of a complex $E$ and $\mathbb D_XE=\mathbf R\mathcal H\!om_X(E,\OO_X)$ for its derived dual. In the statements about surfaces we assume throughout that $(X,L)$ satisfies the hypotheses of Theorem~\ref{thm:surface}. For cohomological ranks we allow a polarized abelian variety $(A,L)$ of arbitrary dimension over any field.

\smallskip

\subsection{The \texorpdfstring{$(\alpha,\beta)$}{(alpha,beta)}-plane of a polarized surface}\label{subsec:plane}
Set $\ell=L^2$ and $\ch^\beta=e^{-\beta L}\ch$ for $\beta\in\mathbb R$, and identify $\ch_2$ with its degree. For $V\in\Db(X)$ put
\begin{equation*}
 \begin{aligned}
 R_\beta(V)&=L\cdot\ch_1^\beta(V)
   =L\cdot\ch_1(V)-\beta\ell\,\rk V,\\
 D_\beta(V)&=\ch_2^\beta(V)
   =\ch_2(V)-\beta L\cdot\ch_1(V)+\tfrac12\beta^2\ell\,\rk V
 \end{aligned}
\end{equation*}
and for $\alpha\ge0$ write
\begin{equation*}
 D_{\alpha,\beta}(V)=D_\beta(V)-\tfrac12\alpha^2\ell\,\rk V,
 \qquad Z_{\alpha,\beta}=-D_{\alpha,\beta}+i\,R_\beta.
\end{equation*}
We call $R_\beta$ the \emph{tilted rank} and refer to $D_\beta$ and $D_{\alpha,\beta}$ as the \emph{tilted degrees}. The function $R_\beta$ is nonnegative on the heart $\Coh^\beta(X)$ defined below, just as ordinary rank is on $\Coh(X)$. For positive tilted rank, the slope $\nu_{\alpha,\beta}=D_{\alpha,\beta}/R_\beta$ is a ratio of degree to rank, as is $\mu_L$. Note that $D_{0,\beta}=D_\beta$.
With $x=-\beta$ as the variable, we have 
\begin{equation}\label{eq:diff_deg_rk}
    \tfrac{d}{dx}D_{\alpha,-x}=R_{-x} \quad\text{and}\quad \tfrac{d}{dx}R_{-x}=\ell\rk.
\end{equation}

For a coherent sheaf $F$, we define its slope with respect to $L$ by
\begin{equation*}
\mu_L(F)=\frac{L\cdot c_1(F)}{\ell\,\operatorname{rk} F}
\end{equation*}
if $\operatorname{rk} F>0$, and set $\mu_L(F)=+\infty$ otherwise.
We consider the full subcategories
\begin{equation*}
    \mathcal T_\beta:=\{F\in\Coh(X)\mid \mu_L^-(F)>\beta\}, \qquad \mathcal{F}_\beta:=\{F\in\Coh(X)\mid \mu_L^+(F)\leq \beta\},
\end{equation*}
of $\Coh(X)$, where $\mu_L^+(F)$ and  $\mu_L^-(F)$ denote the maximal and minimal slopes, respectively, of the Harder--Narasimhan (HN) factors with respect to $\mu_L$-stability.
We include the zero sheaf in both subcategories. Then $(\mathcal{T}_\beta,\mathcal{F}_\beta)$ is a torsion pair on $\Coh(X)$, and its tilt $\Coh^\beta(X)=\langle\mathcal F_\beta[1],\mathcal T_\beta\rangle$ is the heart of a bounded $t$-structure on $\Db(X)$ with cohomology functors $H^j_\beta$. Write $t_\beta V$ for the $\mathcal T_\beta$-part of a sheaf $V$, so that $H^0_\beta(V)=t_\beta V$. For a complex $E\in\Db(X)$ and an integer $j\in \Z$, the torsion decomposition of $H^j(E)$ is
\begin{equation}\label{eq:tilt-sheaves}
 0\longrightarrow H^0(H^j_\beta(E))\longrightarrow H^j(E)
   \longrightarrow H^{-1}(H^{j+1}_\beta(E))\longrightarrow0 .
\end{equation}
Indeed, the spectral sequence $H^p(H^q_\beta(E))\Rightarrow H^{p+q}(E)$ degenerates at the second page, since only the columns $p=-1,0$ can be nonzero.

Let $\Lambda$ be the image in $\Z^2\oplus\tfrac12\Z$ of the numerical class map
\begin{equation*}v(V) = (v_0(V), v_1(V), v_2(V)) =(L^2\cdot\rk V,L\cdot\ch_1(V),\ch_2(V)).\end{equation*}
For $\alpha>0$ the pair $\sigma_{\alpha,\beta}=(Z_{\alpha,\beta},\Coh^\beta(X))$ is a Bridgeland stability condition with support form $\overline\Delta=v_1^2-2v_0v_2$ on $\Lambda$ \cite[Theorem~2.6]{LahozRojas:ChernDegree}. For the construction over $\mathbb C$, see \cite[\S\S6--7]{Bridgeland:K3Surfaces} for K3 surfaces and \cite[\S2]{ArcaraBertram:Stability} and \cite[Theorems~6.10 and~6.13]{MacriSchmidt:Lectures} for general surfaces. For the Bogomolov inequality in positive characteristic under our hypotheses, see \cite[Theorem~7.1]{Langer:LogarithmicSurfaces}. When $\alpha=0$ and $\beta\in\Q$, the same pair is a weak stability condition \cite[\S2, after Example~2.12]{LahozRojas:ChernDegree}. See \cite[\S2.1]{LahozRojas:ChernDegree} for weak stability conditions and their HN filtrations. Thus HN filtrations exist throughout the parameter range
\begin{equation}\label{eq:parameter-range}
 (\alpha,\beta)\in(\R_{>0}\times\R)\cup(\{0\}\times\Q).
\end{equation}
The corresponding slope is $\nu_{\alpha,\beta}=D_{\alpha,\beta}/R_\beta$ if $R_\beta>0$, and $\nu_{\alpha,\beta}=+\infty$ if $R_\beta=0$.

The following description of the nonnegative part of an HN filtration is well known.

\begin{lemma}\label{lem:hn-maximum}
Let $(\alpha,\beta)$ be as in \eqref{eq:parameter-range}, and let $F\in\Coh^\beta(X)$. Let $U\subseteq F$ be the subobject formed by the HN factors of $F$ with nonnegative slope $\nu_{\alpha,\beta}$. Then
\begin{equation*}
 D_{\alpha,\beta}(U)=\max_{S\subseteq F}D_{\alpha,\beta}(S),
\end{equation*}
where $S$ runs through the subobjects of $F$ in $\Coh^\beta(X)$.
\end{lemma}

\begin{proof}
We follow the argument of \cite[Lemmas~1.6 and~3.1]{Lahoz:PiecewisePolynomial}.
Write $P=D_{\alpha,\beta}$.
For a nonzero object $G$ of $\Coh^\beta(X)$, we have $P(G)\ge0$ if its slope is nonnegative, and $P(G)<0$ otherwise. When $R_\beta(G)>0$, this follows from the definition of the slope. When $R_\beta(G)=0$, it follows from the condition $\operatorname{Re}Z_{\alpha,\beta}(G)\le0$ in the definition of a weak stability function.
Let $S\subseteq F$, let $S'$ be the image of $S$ in $F/U$, and put $S''=S\cap U$.
The HN factors of the subobject $S'$ of $F/U$ have negative slope, and those of the quotient $U/S''$ of $U$ have nonnegative slope. Indeed, a subobject cannot have a larger maximal HN slope, nor can a quotient have a smaller minimal HN slope. Hence $P(S')\le0\le P(U/S'')$, and
\begin{equation*}
 P(S)=P(S'')+P(S')\le P(S'')=P(U)-P(U/S'')\le P(U).\qedhere
\end{equation*}
\end{proof}

The point of Lemma~\ref{lem:hn-maximum} is that it describes the positive part of the HN filtration without mentioning the filtration, in a way which makes sense for every $\alpha\ge0$ on the fixed heart $\Coh^\beta(X)$; this is how we compare $\alpha>0$ with $\alpha=0$ in Proposition~\ref{prop:boundary-convergence}.
It also explains why Chern degree functions behave like convex functions: by the definition in Subsection~\ref{subsec:chern-degrees}, $\chd^0_{F,L}(-\beta)=\max_{S\subseteq F}D_\beta(S)$ is a maximum of values of quadratic polynomials in $\beta$.

Fix $\alpha>0$ and write $\sigma_x=\sigma_{\alpha,-x}$ and $Z_x=Z_{\alpha,-x}$.
The family $x\mapsto\sigma_x$ is continuous as in \cite[Theorem~6.10]{MacriSchmidt:Lectures}.
For a Bridgeland stability condition $\sigma=(Z,\mathcal A)$ and a continuous function $g\colon\R\to\R$, put
\begin{equation*}
 M_g(\sigma,E)=\sum_i g(\psi_i)|Z(G_i)|,
\end{equation*}
where $G_i$ are the $\sigma$-HN factors of $E$ and $\psi_i$ are their phases.
Set $M_g(\sigma,0)=0$. The constant weight $g=1$ gives the mass $m_\sigma(E)$ of \cite[Section~8]{Bridgeland:Stability}.

Proposition~\ref{prop:hn-weighted-sums} summarizes the properties of the path $x\mapsto\sigma_x$ needed below.

\begin{proposition}\label{prop:hn-weighted-sums}
Let $E\in\Db(X)$.
\begin{enumerate}[\upshape(i)]
\item For every continuous $g\colon\R\to\R$, the function $x\mapsto M_g(\sigma_x,E)$ is continuous.
\item Fix $x_0$ and let $E_1,\ldots,E_m$ be the $\sigma_{x_0}$-HN factors of $E$ in order of decreasing phase. Choose disjoint closed intervals $J_j$ containing the respective phases in their interiors. For $x$ sufficiently close to $x_0$, the $\sigma_x$-HN factors of $E$ are exactly those of $E_1,\ldots,E_m$ and all phases of the $\sigma_x$-HN factors of $E_j$ lie in $J_j$.
\item Fix a norm on $\Lambda_{\R}=\Lambda\otimes_{\Z}\R$. For each compact interval $J$ there is a constant $C_J$ such that, for every $x\in J$ and every object $V\in\Db(X)$, the $\sigma_x$-HN factors $G_i$ of $V$ satisfy
\begin{equation*}
 \sum_i\|v(G_i)\|\le C_J\,m_{\sigma_x}(V).
\end{equation*}
\end{enumerate}
\end{proposition}

\begin{proof}
For \textup{(ii)}, the smallest and largest HN phases of a fixed object vary continuously \cite[Proposition~8.1]{Bridgeland:Stability}. Since $E_j$ is $\sigma_{x_0}$-semistable, both are equal to its phase at $x_0$. Hence all phases of the $\sigma_x$-HN factors of $E_j$ remain in $J_j$ for $x$ close to $x_0$. Refining the $\sigma_{x_0}$-HN filtration of $E$ by the $\sigma_{x}$-HN filtrations of the $E_j$ gives a filtration of $E$ with $\sigma_x$-semistable factors. Since the intervals $J_j$ are disjoint, the phases of these factors strictly decrease, so this is the $\sigma_{x}$-HN filtration of $E$ by uniqueness.

For \textup{(i)} we follow the proof of \cite[Proposition~3.2]{HalpernLeistnerRobotis:DeformedMass}, where the continuity is proved on the whole space of stability conditions.
By \textup{(ii)} we have $M_g(\sigma_x,E)=\sum_jM_g(\sigma_x,E_j)$ for $x$ close to $x_0$, so we may assume that $E$ is $\sigma_{x_0}$-semistable, of phase $\phi$.
As $x\to x_0$, the phases $\psi_i$ of the $\sigma_x$-HN factors $G_i$ of $E$ tend to $\phi$ uniformly and $m_{\sigma_x}(E)\to|Z_{x_0}(E)|$, by the definition of the metric of \cite[Proposition~8.1]{Bridgeland:Stability}.
Hence $M_g(\sigma_x,E)-g(\phi)\,m_{\sigma_x}(E)=\sum_i\bigl(g(\psi_i)-g(\phi)\bigr)|Z_x(G_i)|$ tends to zero, and $M_g(\sigma_x,E)\to g(\phi)|Z_{x_0}(E)|=M_g(\sigma_{x_0},E)$.

For \textup{(iii)}, choose $x_*\in J$ and write $\tau=\sigma_{x_*}$. The support property at $\tau$ gives a positive number $C_\tau$ such that $\|v(H)\|\le C_\tau |Z_{x_*}(H)|$ for each $\tau$-semistable $H$. For any object $B$, we have $\|v(B)\|\le C_\tau m_\tau(B)$ by summing over the $\tau$-HN factors of $B$. Since the path $x\mapsto\sigma_x$ is continuous for the metric $d$ of \cite[Proposition~8.1]{Bridgeland:Stability} and $J$ is compact, the definition of $d$ gives
\begin{equation*}
 \delta_\tau:=\max_{x\in J}d(\tau,\sigma_x)<\infty\quad\text{and}\quad\left|\log\frac{m_\tau(B)}{m_{\sigma_x}(B)}\right|\le \delta_\tau\quad\text{for }x\in J\text{ and }B\ne0.
\end{equation*}
Apply these bounds to each $\sigma_x$-HN factor $G_i$ of $V$ and sum, using $m_{\sigma_x}(G_i)=|Z_x(G_i)|$. This proves \textup{(iii)} with $C_J=C_\tau e^{\delta_\tau}$.
\end{proof}

\subsection{Chern degree functions}\label{subsec:chern-degrees}
Fix $\beta\in\Q$ and consider the weak stability condition at $(0,\beta)$ from Subsection~\ref{subsec:plane}. We recall the definition of Chern degree functions from \cite[Definition~3.1]{LahozRojas:ChernDegree}.
For an object $F$ in $\Coh^\beta(X)$ with weak HN factors $U_i$ of slopes $\nu_i=\nu_{0,\beta}(U_i)$, the Chern degrees at $-\beta$ are defined by
\begin{equation*}
 \chd^0_{F,L}(-\beta)=\sum_{\nu_i\ge0}D_\beta(U_i),\qquad
 \chd^1_{F,L}(-\beta)=-\sum_{\nu_i<0}D_\beta(U_i).
\end{equation*}
The difference $\chd^0_{F,L}(-\beta)-\chd^1_{F,L}(-\beta)$ equals $D_\beta(F)$. For an object $E$ of $\Db(X)$ and an integer $k\in\Z$, the Chern degree function is defined by
\begin{equation}\label{eq:cdf-derived}
 \chd^k_{E,L}(-\beta)
  =\chd^0_{H^k_\beta(E),L}(-\beta)
   +\chd^1_{H^{k-1}_\beta(E),L}(-\beta).
\end{equation}
If the ordinary cohomology of $E$ is concentrated in $[m,n]$, then by \eqref{eq:tilt-sheaves} the tilted cohomology is concentrated in $[m,n+1]$. Thus the Chern degrees vanish for $k\notin[m,n+2]$.

\begin{theorem}\label{thm:LR-input}
For $E\in\Db(X)$ and $k\in\Z$, the function $\chd^k_{E,L}$ extends uniquely to a continuous function on $\R$. On each side of every rational point it agrees locally with a polynomial of the form
\begin{equation}\label{eq:piece-lattice}
 P(x)=\tfrac12 Ax^2+Bx+\tfrac12 C,\qquad A,B,C\in\Z .
\end{equation}
\end{theorem}
\begin{proof}
Continuity and the one-sided polynomial formulas follow from \cite[Theorem~A]{LahozRojas:ChernDegree}. By \cite[Corollaries~4.14 and~4.18 and the proof of Theorem~A(1)]{LahozRojas:ChernDegree}, the polynomial on the left is a finite signed sum of terms $D_{-x}(W)$ for fixed classes $W\in K_0(X)$. For each such class,
\begin{equation*}
 D_{-x}(W)=\tfrac12\ell\,\rk(W)x^2+\bigl(L\cdot\ch_1(W)\bigr)x+\ch_2(W).
\end{equation*}
The three numbers $\ell\,\rk(W)$, $L\cdot\ch_1(W)$ and $2\ch_2(W)$ are integers. This gives \eqref{eq:piece-lattice} for the polynomial on the left. By duality \cite[Proposition~3.5(2)]{LahozRojas:ChernDegree}, we obtain the polynomial on the right from the polynomial on the left for $\mathbb D_XE$ in degree $2-k$ by replacing $x$ with $-x$.
\end{proof}

\subsection{Cohomological rank functions}\label{subsec:ranks}
Let $(A,L)$ be a polarized abelian variety of dimension $g$ over a field $K$. Write $\widehat A$ for its dual and $P_\eta$ for the algebraically trivial line bundle corresponding to $\eta\in \widehat A$. For $F\in\Db(A)$ and $x=a/b\in\Q$ with $b>0$, set
\begin{equation}\label{eq:rank-definition}
 \begin{aligned}
 F_x&=[b]^*F_{\overline K}\otimes L_{\overline K}^{ab}\otimes P_\eta,
     \qquad \eta\in\widehat A_{\overline K}\ \text{general},\\
 h^k_{F,L}(x)&=b^{-2g}\dim_{\overline K}\mathbb H^k(A_{\overline K},F_x).
 \end{aligned}
\end{equation}
Here $[b]$ denotes multiplication by $b$. The dimension in \eqref{eq:rank-definition} is constant on a dense open subset of $\widehat A_{\overline K}$ and is unchanged by further field extensions. Independence of the representation of $x$ as a fraction follows from \cite[Definition~2.1]{JiangPareschi:CohomologicalRankFunctions} in characteristic zero and from \cite[\S2]{Caucci:BasepointFreeness} in positive characteristic. We may thus work over $\overline K$ and omit the base change from the notation. We write $h^k_F=h^k_{F,L}$ when $L$ is fixed.

We record some useful properties of these functions. Unless otherwise specified, $F$ is an object of $\Db(A)$ and $k\in\Z$.
\begin{enumerate}[label=\textup{(\arabic*)},ref=\arabic*,leftmargin=*]
\item\label{rank:vanishing} \emph{Vanishing and duality.}
For a coherent sheaf $V$ we have $h^i_V(x)=0$ for all $i>0$ and all sufficiently large rational $x$. Let $\chi_F$ denote the Hilbert polynomial with respect to $L$. For $x\in\Q$, we have
\begin{equation}\label{eq:rank-identities}
 h^k_F(x)=h^{g-k}_{\mathbb D_AF}(-x),\qquad
 \sum_i(-1)^i h^i_F(x)=\chi_F(x).
\end{equation}
See \cite[\S2, properties (a)--(c)]{JiangPareschi:CohomologicalRankFunctions} for characteristic zero and \cite[Remark~2.1]{Caucci:BasepointFreeness} for positive characteristic.

\item\label{rank:germs} \emph{One-sided polynomiality.}
For each $x_0\in\Q$ there are polynomials $P^-,P^+\in\Q[x]$ of degree at most $g$ such that $h^k_F$ agrees with $P^-$ on the rational points of a left neighborhood of $x_0$ and with $P^+$ at those of a right neighborhood. Both polynomials take the value $h^k_F(x_0)$ at $x_0$. See \cite[Corollaries~2.6 and~2.7]{JiangPareschi:CohomologicalRankFunctions} for characteristic zero and see \cite[Remark~2.1]{Caucci:BasepointFreeness} and \cite[Remark~6.1 and Theorem~6.2(1)]{LahozRojas:ChernDegree} for positive characteristic.

\item\label{rank:continuity} \emph{Continuity in every degree.}
Each $h^k_F$ extends uniquely to a continuous function on $\R$. In characteristic zero, this follows from \cite[Theorem~3.2]{JiangPareschi:CohomologicalRankFunctions}. In positive characteristic, the case of abelian surfaces follows from \cite[Theorems~A and~D]{LahozRojas:ChernDegree}. See Appendix~\ref{sec:appendix} for a proof in arbitrary dimension and characteristic.

\end{enumerate}

\section{Semiconvexity of Chern degree functions}\label{sec:semiconvex}

Let $I\subset\R$ be an open interval and let $f\colon I\to\R$ be continuous. We say that $f$ is convex if  $f((1-\lambda)x+\lambda y)\le (1-\lambda)f(x)+\lambda f(y)$ for all $x,y\in I$ and $0\le\lambda\le1$. Equivalently, $f''\ge0$ in the sense of distributions \cite[Theorem~1.29]{Simon:Convexity}, meaning that
\begin{equation}\label{eq:nonnegative-distribution}
 \langle f'',\varphi\rangle=\int_I f(t)\varphi''(t)\,dt\ge0
 \qquad\text{for every nonnegative }\varphi\in C_c^\infty(I).
\end{equation}
We say that $f$ is \emph{semiconvex} on $I$ if $f(x)+Cx^2/2$ is convex for some $C\ge0$, or equivalently if $f''\ge -C\,dt$ in the sense of distributions. In this section, we prove that Chern degree functions are semiconvex on $\R$.
We deduce this from the convexity of auxiliary functions $u^k_E$, which we use again in Subsection~\ref{subsec:effective}.

Lemma~\ref{lem:hn-maximum} suggests why convexity should arise. For fixed rational $\beta$, the object $T=H^k_\beta(E)$ contributes the term $\chd^0_{T,L}(-\beta)=\max_{S\subseteq T}D_\beta(S)$ to $\chd^k_{E,L}(-\beta)$. As functions of $x=-\beta$, the quadratic polynomials in this maximum have second derivatives $\ell\rk S\ge-\ell\rk H^{-1}(T)$. Thus, if the heart were independent of $\beta$, adding $D_{-x}(H^{-1}(T))$ would give a maximum of convex functions.
To account for the dependence of the heart on $\beta$, we express $u^k_E$ in terms of $E$ and its ordinary truncations. We first prove convexity at a fixed height $\alpha>0$, where the HN phases vary continuously, and then let $\alpha$ tend to zero.

We use the notation of Subsection~\ref{subsec:plane}. Fix $E\in\Db(X)$ and $k\in\Z$. Following \cite[Remark~3.2]{LahozRojas:ChernDegree}, we put $I_k=(\tfrac12-k,\tfrac32-k)$. For each $\alpha>0$ and $x\in\R$, let $F_1,\ldots,F_n$ be the HN factors of $E$ for $\sigma_{\alpha,-x}$, with phases $\theta_1>\cdots>\theta_n$. Define
\begin{equation}\label{eq:regularized-def}
 f^k_{\alpha,E}(x)=(-1)^k\sum_{\theta_i\in I_k}D_{\alpha,-x}(F_i)= \sum_{\theta_i\in I_k}(-1)^{k+1}\cos(\pi\theta_i)\cdot|Z_{\alpha,-x}(F_i)|,
\end{equation}
where the second equality follows directly from the definition of $Z_{\alpha,-x}$. We call $f^k_{\alpha,E}$ the \textit{regularization} of $\chd_{E,L}^k$ at \textit{height} $\alpha$.
In fact, the formula for $f^k_{\alpha,E}$ is at height $\alpha$ is the analogue of \eqref{eq:cdf-derived}, with $D_{\alpha,-x}$ in place of $D_{-x}$. The $F_i$ are precisely the HN factors of the objects $H^j_{-x}(E)[-j]$ for $j\in\Z$. The factors of each such object have phases  in $(-j,1-j]$. Thus $f^k_{\alpha,E}(x)=D_{\alpha,-x}(U)-D_{\alpha,-x}(V)$, where $U\subseteq H^k_{-x}(E)$ is the subobject formed by the HN factors with strictly positive slope $\nu_{\alpha,-x}$, and $V$ is the quotient of $H^{k-1}_{-x}(E)$ formed by the HN factors with strictly negative slope. In particular, \eqref{eq:tilt-sheaves} implies that $f^k_{\alpha,E}=0$ for all but finitely many $k$, independently of $\alpha$.

An HN factor crossing a common endpoint of $I_k$ and $I_{k+1}$ can change the polynomial expressions for $f_{\alpha, E}^k$ and $f_{\alpha, E}^{k+1}$. To keep track of one endpoint at a time, we use the partial alternating sums
\begin{equation}\label{eqn:sumes}
 s^k_{\alpha,E}=\sum_{i\le k}(-1)^i f^i_{\alpha,E},
 \qquad
 s^k_E=\sum_{i\le k}(-1)^i\chd^i_{E,L},
\end{equation}
which are finite sums.
The intervals $I_i$ with $i\le k$ cover $(\tfrac12-k,\infty)$ apart from their common endpoints, where $D_{\alpha,-x}$ vanishes on the corresponding factors.
Additivity of $D_{\alpha, -x}$ therefore gives
\begin{equation}\label{eq:partial-polynomial}
 s^k_{\alpha,E}(x)=\sum_{\theta_i>\frac12-k}D_{\alpha,-x}(F_i)=D_{\alpha,-x}(G_x),
\end{equation}
where $G_x\to E$ is obtained by retaining the $\sigma_{\alpha, -x}$-HN factors of phase greater than $\tfrac12-k$. We call this map the \textit{$\sigma_{\alpha, -x}$-HN truncation}. To compare the $\sigma_{\alpha, -x}$-HN truncation $G_x$ with the ordinary truncation $\tau^{\le k-1}E$, we put
\begin{equation}\label{eqn:u}
 \begin{aligned}
 u^k_{\alpha,E}(x)&=(-1)^k\Bigl(s^k_{\alpha,E}(x)-D_{\alpha,-x}\bigl(\tau^{\le k-1}E\bigr)\Bigr),\\
 u^k_E(x)&=(-1)^k\Bigl(s^k_E(x)-D_{-x}\bigl(\tau^{\le k-1}E\bigr)\Bigr),
 \end{aligned}
\end{equation}
where $D_{-x}(\tau^{\le k-1}E)=\sum_{j<k}(-1)^jD_{-x}(H^j(E))$.
The difference between the two truncation classes in $K_0(X)$ is determined by $H^k_{-x}(E)$ and its positive-slope part, as shown in \eqref{eqn:classe} below. By subtracting consecutive partial sums and using
$[\tau^{\le k-1}E]-[\tau^{\le k-2}E]=(-1)^{k-1}[H^{k-1}(E)]$, we obtain
\begin{equation}\label{eqn:f-de-u}
 \begin{aligned}
 f^k_{\alpha,E}(x)&=u^k_{\alpha,E}(x)+u^{k-1}_{\alpha,E}(x)-D_{\alpha,-x}\bigl(H^{k-1}(E)\bigr),\\
 \chd^k_{E,L}(x)&=u^k_E(x)+u^{k-1}_E(x)-D_{-x}\bigl(H^{k-1}(E)\bigr).
 \end{aligned}
\end{equation}

\begin{lemma}\label{lem:finite-alpha}
For any $\alpha>0$, the function $f^k_{\alpha,E}$ is continuous and piecewise polynomial of degree at most two, with finitely many pieces on each compact interval.
The same holds for $s^k_{\alpha,E}$ and $u^k_{\alpha,E}$.
\end{lemma}

\begin{proof}
The case $E=0$ is immediate. Set
\begin{equation*}
 c_k(t)=(-1)^{k+1}\cos(\pi t),\qquad g_k(t)=\mathbf{1}_{I_k}(t)c_k(t).
\end{equation*}
Since $c_k$ is positive on $I_k$ and vanishes at both endpoints, $g_k$ is continuous and nonnegative. The second expression in \eqref{eq:regularized-def} gives $f^k_{\alpha,E}(x)=M_{g_k}(\sigma_x,E)$, which is continuous by Proposition~\ref{prop:hn-weighted-sums}\textup{(i)}.

Fix a compact interval $J$. For $x\in J$, set $w_x=\sum_{\theta_i\in I_k}v(F_i)$, where the $F_i$ are the $\sigma_x$-HN factors of $E$, as in \eqref{eq:regularized-def}. By Proposition~\ref{prop:hn-weighted-sums}\textup{(iii)}, there is a constant $C_J$ such that
\begin{equation*}
 \|w_x\|\le\sum_i\|v(F_i)\|\le C_J\,m_{\sigma_x}(E).
\end{equation*}
The function $x\mapsto m_{\sigma_x}(E)$ is continuous by Proposition~\ref{prop:hn-weighted-sums}\textup{(i)} with $g = 1$. Thus for some $C_J'$ depending on $J$, we have $m_{\sigma_x}(E)\leq C_J'$ for all $x\in J$. Hence the $w_x$ lie in a bounded subset of the lattice $\Lambda$ and take only finitely many values. Each such value $w=(w_0,w_1,w_2)$ determines the polynomial
\begin{equation*}
 q_w(t)=(-1)^k\bigl(w_2+t w_1+\tfrac12(t^2-\alpha^2)w_0\bigr).
\end{equation*}
By \eqref{eq:regularized-def}, we have $f^k_{\alpha,E}(x)=q_{w_x}(x)$. Only finitely many values of $w_x$ occur. Remove the finitely many points where distinct polynomials in this list agree. On each remaining component,  continuity forces $f_{\alpha,E}^k$ to agree with a single polynomial. The same conclusion holds for $s^k_{\alpha,E}$ and $u^k_{\alpha,E}$, since they are finite sums of such functions and of polynomials.
\end{proof}

The next proposition supplies the convexity used here and the slope estimates used in Subsection~\ref{subsec:effective}.

\begin{proposition}\label{prop:u-convexa}
Fix $\alpha>0$.
The function $u^k_{\alpha,E}$ is convex on $\R$. For each $x_0\in\R$, put $T=H^k_{-x_0}(E)$. Then
\begin{equation}\label{eqn:pendents}
 (u^k_{\alpha,E})'_-(x_0)\le R_{-x_0}\bigl(H^0(T)\bigr)
 \qquad\text{and}\qquad
 (u^k_{\alpha,E})'_+(x_0)\ge R_{-x_0}\bigl(H^{-1}(T)\bigr).
\end{equation}
Consequently, for $C=\ell\,\rk H^{k-1}(E)$, the function $x\mapsto f^k_{\alpha,E}(x)+Cx^2/2$ is convex on $\R$.
\end{proposition}

\begin{proof}
Write $u_\alpha=u^k_{\alpha,E}$ and $t=\tfrac12-k$.

\smallskip
\noindent\emph{Step 1.}
For $x\in\R$, put $T_x=H^k_{-x}(E)$, and let $U_x\subseteq T_x$ be the subobject formed by the $\sigma_x$-HN factors of $T_x$ with strictly positive slope $\nu_{\alpha,-x}$.
We claim that, in $K_0(X)$,
\begin{equation}\label{eqn:classe}
 (-1)^k\bigl([G_x]-[\tau^{\le k-1}E]\bigr)=[U_x]+[H^{-1}(T_x)].
\end{equation}
Indeed, as noted after \eqref{eq:regularized-def}, the HN factors of $E$ are those of the objects $H^i_{-x}(E)[-i]$, whose phases lie in $(-i,1-i]$.
So the factors of phase greater than $t$ are those of $H^i_{-x}(E)[-i]$ for $i<k$ and those of $U_x[-k]$. It follows that
\begin{equation*}
 [G_x]=\sum_{i<k}(-1)^i[H^i_{-x}(E)]+(-1)^k[U_x]
 =\sum_{j<k}(-1)^j[H^j(E)]+(-1)^k[H^{-1}(T_x)]+(-1)^k[U_x],
\end{equation*}
where the second equality follows from \eqref{eq:tilt-sheaves}. The first sum in the last expression equals $[\tau^{\le k-1}E]$, which proves the claim.
By \eqref{eq:partial-polynomial} and \eqref{eqn:u}, we obtain
\begin{equation}\label{eqn:u-alpha}
 u_\alpha(x)=D_{\alpha,-x}(U_x)+D_{\alpha,-x}\bigl(H^{-1}(T_x)\bigr).
\end{equation}

\smallskip
\noindent\emph{Step 2.}
Fix $x_0\in\R$ and put
\begin{equation*}
 p(x)=D_{\alpha,-x}(U_{x_0})+D_{\alpha,-x}\bigl(H^{-1}(T_{x_0})\bigr).
\end{equation*}
Then $p(x_0)=u_\alpha(x_0)$ by \eqref{eqn:u-alpha}, and we claim that $p(x)\le u_\alpha(x)$ for $x$ near $x_0$.
By \eqref{eqn:classe} at $x_0$ and \eqref{eqn:u}, this means that
\begin{equation}\label{eqn:suport}
 (-1)^k\bigl(s^k_{\alpha,E}(x)-D_{\alpha,-x}(G_{x_0})\bigr)\ge0 .
\end{equation}
Let $E_1,\dots,E_m$ be the $\sigma_{x_0}$-HN factors of $E$, with phases $\phi_1>\dots>\phi_m$, so that $[G_{x_0}]=\sum_{\phi_j>t}[E_j]$.
Choose the intervals $J_j$ in Proposition~\ref{prop:hn-weighted-sums}\textup{(ii)} small enough that $J_j$ lies to the right of $t$ if $\phi_j>t$, to its left if $\phi_j<t$, and inside $(t-1,t+1)$ if $\phi_j=t$.
For $x$ near $x_0$, the $\sigma_x$-HN factors of $E$ are those of the $E_j$, taken in order. The factors of each $E_j$ have phases in $J_j$. If $\phi_j>t$, all the factors of $E_j$ contribute to the sum in \eqref{eq:partial-polynomial}, and their contributions add up to $D_{\alpha,-x}(E_j)$. If $\phi_j<t$, none of them contributes. If $\phi_j=t$, the factors that contribute have phases in $(t,t+1)=I_k$. On such factors, $(-1)^kD_{\alpha,-x}$ is positive, as in the proof of Lemma~\ref{lem:finite-alpha}.
This proves \eqref{eqn:suport}.

\smallskip
\noindent\emph{Step 3.}
Write $T=T_{x_0}$ and $U=U_{x_0}$.
Since $\tfrac{d}{dx}D_{\alpha,-x}(V)=R_{-x}(V)$ and $\tfrac{d^2}{dx^2}D_{\alpha,-x}(V)=\ell\rk V$, we have
\begin{equation*}
 p''=\ell\bigl(\rk U+\rk H^{-1}(T)\bigr),\qquad p'(x_0)=R_{-x_0}(U)+R_{-x_0}\bigl(H^{-1}(T)\bigr).
\end{equation*}
Ordinary cohomology gives an injection $H^{-1}(U)\hookrightarrow H^{-1}(T)$, so $\rk U\ge-\rk H^{-1}(U)\ge-\rk H^{-1}(T)$ and $p''\ge0$.
Since $U$ and $T/U$ lie in $\Coh^{-x_0}(X)$, we have $0\le R_{-x_0}(U)\le R_{-x_0}(T)=R_{-x_0}(H^0(T))-R_{-x_0}(H^{-1}(T))$.
Hence
\begin{equation}\label{eqn:pendent}
 R_{-x_0}\bigl(H^{-1}(H^k_{-x_0}(E))\bigr)\le p'(x_0)\le R_{-x_0}\bigl(H^0(H^k_{-x_0}(E))\bigr).
\end{equation}

\smallskip
\noindent\emph{Step 4.}
By Step~2, the function $u_\alpha-p$ has a local minimum at $x_0$.
Thus $(u_\alpha)'_-(x_0)\le p'(x_0)\le(u_\alpha)'_+(x_0)$. Together with \eqref{eqn:pendent}, this gives \eqref{eqn:pendents}. Moreover, if $u_\alpha$ is a polynomial near $x_0$, then $u_\alpha''(x_0)\ge p''\ge0$ by Step~3. By Lemma~\ref{lem:finite-alpha}, $u_\alpha$ is continuous and piecewise polynomial, with a locally finite set $\Sigma$ of critical points. For every nonnegative $\varphi\in C_c^\infty(\R)$, integrating by parts twice on each polynomial piece gives
\begin{equation*}
 \langle u_\alpha'',\varphi\rangle
 =\int_{\R\setminus\Sigma}u_\alpha''(t)\varphi(t)\,dt
  +\sum_{a\in\Sigma}\bigl((u_\alpha)'_+(a)-(u_\alpha)'_-(a)\bigr)\varphi(a)
 \ge0.
\end{equation*}
Hence $u_\alpha$ is convex by \eqref{eq:nonnegative-distribution}. The last assertion follows from \eqref{eqn:f-de-u}, because $Cx^2/2-D_{\alpha,-x}(H^{k-1}(E))$ is a polynomial of degree at most one in $x$.
\end{proof}

Recall that for fixed rational number $\beta$, the pairs $\sigma_{\alpha,\beta}$ with $\alpha\ge0$ share the heart $\Coh^\beta(X)$. We show the following proposition.

\begin{proposition}
\label{prop:boundary-convergence}
As $\alpha\to0^{+}$, the functions $f^k_{\alpha,E}$ converge to
$\chd^k_{E,L}$ uniformly on compact intervals. Consequently, the functions $s^k_{\alpha,E}$ and $u^k_{\alpha,E}$ converge locally uniformly to $s^k_E$ and $u^k_E$, repsectively.
\end{proposition}

\begin{proof}
We first prove the convergence at rational points, as in \cite[Lemma~1.6]{Lahoz:PiecewisePolynomial}. Fix $\beta\in\Q$. For $\alpha\ge0$ and $F\in\Coh^\beta(X)$, let $M_\alpha(F)$ denote the maximum of $D_{\alpha,\beta}$ over all subobjects of $F$. This maximum exists by \eqref{eq:parameter-range} and Lemma~\ref{lem:hn-maximum}.
Set $\varepsilon=\alpha^2\ell/2$.
Every subobject $S\subset F$ satisfies $\rk S\ge-\rk H^{-1}(F)$ since $H^{-1}(S)\hookrightarrow H^{-1}(F)$. It follows that
\begin{equation}\label{eq:maximum-estimate}
 M_0(F)-\varepsilon\,\rk U_0 = D_{\alpha, \beta}(U_0)
 \le M_\alpha(F)
 \le M_0(F)+\varepsilon\,\rk H^{-1}(F),
\end{equation}
where $U_0\subseteq F$ is chosen so that $D_\beta(U_0)=M_0(F)$.
Thus $M_\alpha(F)$ converges to $M_0(F)$ as $\alpha\to 0^{+}$. Put $F_j=H^j_\beta(E)$. By Lemma~\ref{lem:hn-maximum}, the description of $f^k_{\alpha,E}$ following \eqref{eq:regularized-def} gives
\begin{equation*}
 f^k_{\alpha,E}(-\beta)=M_\alpha(F_k)+M_\alpha(F_{k-1})
   -D_{\alpha,\beta}(F_{k-1}).
\end{equation*}
Hence $f^k_{\alpha,E}(-\beta)$ converges to $M_0(F_k)+M_0(F_{k-1})-D_{0,\beta}(F_{k-1})$ as $\alpha\to 0^{+}$. This limit equals $\chd^k_{E,L}(-\beta)$ by \eqref{eq:cdf-derived}.

Let $(\alpha_n)$ be any sequence of positive real numbers tending to zero. By Proposition~\ref{prop:u-convexa}, the functions $g_n(x)=f^k_{\alpha_n,E}(x)+Cx^2/2$ are convex on $\R$ with the same constant $C=\ell\,\rk H^{k-1}(E)$. We have shown that $g_n(x)\to g(x):=\chd^k_{E,L}(x)+Cx^2/2$ for every $x\in\Q$. Since $\Q$ is dense in $\R$, \cite[Theorem~10.8]{Rockafellar:ConvexAnalysis} gives locally uniform convergence to a convex function. The limit is continuous and agrees with $g$ on $\Q$. Since $g$ is continuous by Theorem~\ref{thm:LR-input}, the limit agrees with $g$ on all of$\R$. Subtracting $Cx^2/2$ gives the desired convergence along every such sequence. The assertion for $s^k_{\alpha,E}$ and $u^k_{\alpha,E}$ follows from \eqref{eqn:sumes} and \eqref{eqn:u}, because $D_{\alpha,-x}(\tau^{\le k-1}E)-D_{-x}(\tau^{\le k-1}E)=-\tfrac12\alpha^2\ell\,\rk(\tau^{\le k-1}E)$ does not depend on $x$.
\end{proof}

\begin{corollary}\label{cor:semiconvex}
For every $E$ and every $k$, the function $u^k_E$ is convex on $\R$, as is the function $x\mapsto\chd^k_{E,L}(x)+\ell\,\rk H^{k-1}(E)x^2/2$. In particular, $\chd^k_{E,L}$ is semiconvex.
\end{corollary}

\begin{proof}
By Propositions~\ref{prop:u-convexa} and~\ref{prop:boundary-convergence}, these functions are pointwise limits of convex functions.
\end{proof}

In particular, $\chd^k_{E,L}$ is convex on $\R$ when $H^{k-1}(E)$ is a torsion sheaf, for instance $\chd^0_{F,L}$ for a coherent sheaf $F$.
On abelian surfaces over $\mathbb C$, the convexity of $h^0_{F,L}$ was known on the intervals where $F$ stays in the tilted heart \cite[Corollary~6.6(b)]{Lahoz:PiecewisePolynomial}.

\section{Finiteness of critical points on surfaces}\label{sec:rigidity}

\subsection{A discreteness criterion}

The local expressions of Theorem~\ref{thm:LR-input} give no bound on the sizes of their coefficients. However, their common denominator, together with semiconvexity, suffices to control how often these polynomials can change.

\begin{theorem}\label{thm:rigidity}
Let $f\colon\R\to\R$ be continuous and locally semiconvex. Suppose that there is an integer $N>0$ such that, on each side of every rational point, $f$ agrees locally with a polynomial in $N^{-1}\Z[t]_{\le 2}$. The set of points at which $f$ has no polynomial neighborhood is locally finite and coincides with the set of critical points. If $f$ is polynomial on both tails of $\R$, this set is finite.
\end{theorem}

\begin{proof}
Work on a bounded open interval $I$ whose closure lies in an open interval $I^\prime$ with a single semiconvexity bound. By adding to $f$ a large integer multiple of $t^2$ (which preserves the coefficient lattice), we may assume that $f$ is convex on $I^\prime$. Then $f^{\prime\prime}\geq 0$ in the sense of distributions. By the Riesz representation theorem \cite[Theorem~2.14]{Rudin:RealComplexAnalysis}, $f''$ is a positive Radon measure $\mu$ on $I^\prime$, with $\mu([a,b))=f'_-(b)-f'_-(a)$ and $\mu(\{a\})=f'_+(a)-f'_-(a)$ for $a<b$ in $I^\prime$ \cite[Theorem~1.29 and (1.60)-(1.61)]{Simon:Convexity}. Since $\overline I$ is compact in $I'$, we have $\mu(I)<\infty$. Let $\Sigma$ be the set of critical points of $f$ in $I$ and put $V=I\setminus \Sigma$. The one-sided formulas at rational points give a dense open set on which $f$ is locally polynomial of degree at most two. On any interval of smoothness $f^{(3)}$ therefore vanishes identically. Thus $V$ consists precisely of the points with a polynomial neighborhood. Write $V=\cup_i V_i$ as a disjoint union of open intervals. On each component $V_i$, the local polynomial pieces must agree on their overlaps, so a single polynomial $P_i$ represents $f|_{V_i}$. Put
\begin{equation*}
    P_i(x)=A_ix^2+B_ix+C_i, \quad A_i,B_i,C_i\in N^{-1}\Z,\ A_i\geq 0.
\end{equation*}

Two claims will be used throughout the proof.

\smallskip
\noindent\emph{Claim 1.} For every $M\ge 0$, only finitely many distinct polynomials $P_i$ satisfy $P_i^{\prime\prime}\leq M$.

\noindent Indeed, let $T=\sup_I|t|$ and $M_0=\sup_I|f|$. By convexity on $I'$, both one-sided derivatives are bounded on $\overline I$, say by $M_1$ in absolute value. Choose $t_i\in V_i$. If $P_i^{\prime\prime}\leq M$, the identities
\begin{equation*}
 B_i=f'(t_i)-2A_it_i,\qquad
 C_i=f(t_i)-t_i f'(t_i)+A_it_i^2
\end{equation*}
give $0\le A_i\le M/2$, $|B_i|\le M_1+MT$ and $|C_i|\le M_0+TM_1+MT^2/2$. Since the coefficients lie in a discrete set, only finitely many distinct $P_i$ can occur.

\smallskip
\noindent\emph{Claim 2.} Let $J\subset I$ be an open interval on which
$\mu\ge a\,dt$. For each fixed polynomial $P$ with $P''=a$, at most one
component carrying $P$ meets $J$.

\noindent The function $g=f-P$ is convex on $J$. If $g$ vanishes on an open subinterval, the horizontal tangent at any point of that subinterval gives $g\ge 0$ on $J$. The zero set in $J$ is then an interval. If two components carrying $P$ met $J$, the interval in $J$ between them would also carry $P$, contradicting their maximality.

\smallskip
\noindent\emph{Step 1. The critical set has measure zero.}
Consider the Lebesgue decomposition of $\mu$ with respect to the standard Lebesgue measure $dt$ on $I$ \cite[Theorem~6.10]{Rudin:RealComplexAnalysis}:
\begin{equation*}
    \mu=\rho\,dt+\mu_s, \quad \rho\in L^1(I),\rho\geq 0,\mu_s\geq 0, \quad \mu_s\perp dt,
\end{equation*}
where $\rho$ is the Radon--Nikodym derivative of the absolutely continuous part of $\mu$ with respect to $dt$, and $\mu_s$ is the singular part concentrated on a null set. We may think of $\rho$ as the curvature of $f$. For an irrational point $t\in I$ and an integer $q\ge1$, put
\begin{equation*}
 u=\lfloor qt\rfloor/q,\qquad v=u+1/q,\qquad I_q(t)=(u,v).
\end{equation*}
For sufficiently large $q$, we have $I_q(t)\subset I$. The one-sided derivatives at $u,v$ give
\begin{equation*}
 \mu(I_q(t))=f'_-(v)-f'_+(u)\in (N q)^{-1}\Z .
\end{equation*}
The interval $I_q(t)$ lies inside $(t-1/q,t+1/q)$ and has half its length. These intervals therefore shrink nicely to $t$ in the sense of \cite[\S7.9]{Rudin:RealComplexAnalysis}. We extend $\mu|_I$ by zero and apply the Lebesgue differentiation theorem
\cite[Theorems~7.10, 7.13 and~7.14]{Rudin:RealComplexAnalysis} to obtain
\begin{equation*}
    q\mu(I_q(t))=\frac{\mu(I_q(t))}{|I_q(t)|}\longrightarrow \rho(t)
\end{equation*}
for almost every $t$. Since $q\mu(I_q(t))\in N^{-1}\Z$, the convergence implies that for almost every $t\in I$,
\begin{equation}\label{eq:rigidity-mesh}
 \rho(t)\in N^{-1}\Z_{\ge 0},\qquad
 \mu(I_q(t))=\rho(t)|I_q(t)|\quad\text{for all sufficiently large }q .
\end{equation}

Suppose that $\Sigma$ has positive measure and let $m$ be the essential infimum of $\rho$ on $\Sigma$. By \eqref{eq:rigidity-mesh}, we have $m\in N^{-1}\Z_{\ge0}$, and the set $\{t\in\Sigma:\rho(t)=m\}$ has positive measure. Choose an irrational point $t$ in this set satisfying \eqref{eq:rigidity-mesh} and avoiding the countably many endpoints of the $V_i$. We claim that every component meeting a sufficiently small neighborhood of $t$ has curvature $P_i''\ge m$.

Otherwise, one of the finitely many possible curvatures below $m$ occurs in every neighborhood of $t$. Let $a$ be the least such curvature. Take an open interval $J_t\subset I$ containing $t$. The discreteness of curvatures allows us to shrink $J_t$ until every component $V_i$ meeting $J_t$ satisfies $P_i''\ge a$. On each $V_i$ meeting $J_t$, we have $\rho=P_i''\geq a$ almost everywhere. Since $\rho\geq m$ almost everywhere on $\Sigma$, we obtain $\mu\ge a\,dt$ on $J_t$. By Claims~1 and~2, only finitely many components of curvature $a$ can meet $J_t$. Since $t$ is not an endpoint of any component, we can shrink $J_t$ again to avoid these components of curvature $a$, contrary to the choice of $a$.

It follows that $\mu\ge m\,dt$ on a neighborhood of $t$. By
\eqref{eq:rigidity-mesh}, the positive measure $\mu-m\,dt$ has zero mass
on $I_q(t)$ for all sufficiently large $q$. Thus $f''=m\,dt$ on an open interval containing $t$, which makes $f$ a polynomial of degree at most two there. This contradicts $t\in\Sigma$ and so $\Sigma$ is null. Consequently, for every open interval $J\subset I$,
\begin{equation}\label{eqn:densitat}
 \mu\ge a_J\,dt\ \text{ on }J,\qquad\text{where }a_J=\min\{P_i'':V_i\cap J\ne\varnothing\}.
\end{equation}

\smallskip
\noindent\emph{Step 2. Successive differences have zero discriminant near an accumulation point.}
Suppose $\Sigma$ accumulates at $z\in I$ from the left. Then
$z\in\Sigma$, and no component of $V$ ends at $z$ from the left. Start from any $s_0\in\Sigma$ with $s_0<z$. We recursively choose the rightmost piece of minimum curvature as follows. Given $s_{n-1}$, define
\begin{equation*}
 \mathcal{I}_n=\{i: V_i\subset(s_{n-1},z)\},\qquad
 a_n=\min_{i\in\mathcal{I}_n}P_i'',\qquad
 \mathcal M_n=\{i\in\mathcal{I}_n:P_i''=a_n\}.
\end{equation*}
Both endpoints of $(s_{n-1},z)$ belong to $\Sigma$, so every component meeting this interval must be contained in it. Since $V$ is dense, $\mathcal{I}_n\neq\varnothing$. The minimum defining $a_n$ exists, as $P_i''\in N^{-1}\Z_{\ge0}$. By \eqref{eqn:densitat}, we have $\mu\ge a_n\,dt$ on $(s_{n-1},z)$. Claims~1 and~2 make $\mathcal M_n$ finite. Let $i_n$ be the unique
index in $\mathcal M_n$ maximizing $\sup V_i$, and set
\begin{equation*}
 (r_n,s_n)=V_{i_n},\qquad p_n=P_{i_n}.
\end{equation*}
Then $s_{n-1}<s_n<z$ and $s_n\in\Sigma$, so the construction continues inductively. Every component contained in $(s_n,z)$ has curvature strictly greater than $a_n$. Thus $a_{n+1}>a_n$ and $a_n\in N^{-1}\Z_{\geq 0}$ for all $n\geq1$. Consequently $a_n\uparrow\infty$. Moreover, $s_n\uparrow z$, since
otherwise any piece between $\lim s_n$ and $z$ would have curvature at least $a_n$ for every $n$.

We record the errors in value and slope at $z\in I$ by setting
\begin{equation*}
 e_n=f(z)-p_n(z),\quad u_n=f'_-(z)-p_n'(z).
\end{equation*}
The function $f-p_n$ is convex on $(s_{n-1},z)$ and vanishes on $(r_n,s_n)$. Thus $(f-p_n)_{-}^{\prime}$ is nondecreasing on $(s_n,z)$, whence $0\leq f_{-}^\prime(t)-p_n^\prime(t)\leq u_n$ for $t\in (s_n,z)$. The integral formula for convex functions \cite[Theorem~1.28]{Simon:Convexity} gives
\begin{equation*}
    0\leq e_n=\int_{s_n}^{z} \left(f_{-}^\prime(t)-p_n^\prime(t)\right)dt \leq (z-s_n)u_n.
\end{equation*}
Since
$f'_-(s_n)=p_n'(s_n)$, we also have
\begin{equation*}
 u_n+a_n(z-s_n)=f'_-(z)-f'_-(s_n)=\mu([s_n,z))\longrightarrow0
\end{equation*}
by the left continuity of $f_{-}^\prime$ \cite[Theorem~1.26]{Simon:Convexity}. Moreover, $\mu\ge a_{n+1}\,dt$ on $(s_n,z)$, so $u_n\ge(a_{n+1}-a_n)(z-s_n)>0$. It follows that
\begin{equation}\label{eq:rigidity-errors}
 u_n\to0,\qquad e_n\to0,\qquad
 0\le a_ne_n\le\tfrac14\mu([s_n,z))^2\longrightarrow0 .
\end{equation}

For $Q(t)=At^2+Bt+C$ with coefficients in $N^{-1}\Z$, define the discriminant by
\begin{equation*}
 \Disc(Q)=B^2-4AC=Q'(t)^2-2Q''Q(t)\in N^{-2}\Z .
\end{equation*}
Take $Q_n=p_{n+1}-p_n$, so that $Q_n''=a_{n+1}-a_n>0$. The function $f-p_{n+1}$ is convex on $(s_n,z)$, attaining its minimum zero on $V_{i_{n+1}}$. Hence $Q_n(s_n)=-(f-p_{n+1})(s_n)\leq0$ by continuity. Similarly, $f-p_n$ is convex on $(s_{n-1},z)$, attaining its minimum zero on $V_{i_n}$. Thus $f-p_n$ is nonnegative and nondecreasing on $V_{i_{n+1}}$, where it equals the difference of two polynomials. Since $Q_n''>0$, the difference $Q_n$ remains nonnegative and nondecreasing on $(r_{n+1},z)$, so $Q_n(z)\ge0$. Evaluating the discriminant first at $s_n$ and then at $z$ yields
\begin{equation*}
 0\le\Disc(Q_n)\le Q_n'(z)^2=(u_n-u_{n+1})^2\longrightarrow0 .
\end{equation*}
By discreteness, $\Disc(Q_n)=0$ for all sufficiently large $n$. Since $Q_n(s_n)\le0$ and $Q_n''>0$, the double root must be $s_n$. Thus for all sufficiently large $n$,
\begin{equation}\label{eq:left-square-difference}
 p_{n+1}(t)-p_n(t)=\tfrac12(a_{n+1}-a_n)(t-s_n)^2 .
\end{equation}

If $\Sigma$ also accumulates at $z$ from the right, apply the same construction after the reflection $t\mapsto-t$. Denote the resulting polynomials by $q_j$, their curvatures by $b_j\uparrow\infty$, and the left endpoints of the corresponding
components by $\ell_j\downarrow z$. Put $d_j=f(z)-q_j(z)$ and
$v_j=q_j'(z)-f'_+(z)$. Then $d_j\ge0$, $v_j>0$, and
$d_j,v_j,b_jd_j\to0$. For all sufficiently large $j$,
\begin{equation}\label{eq:right-square-difference}
 q_{j+1}(t)-q_j(t)=\tfrac12(b_{j+1}-b_j)(t-\ell_j)^2 .
\end{equation}
The minimum curvature on $(z,\ell_j)$ is $b_{j+1}$. Step~1 gives
\begin{equation}\label{eq:rigidity-right}
 b_{j+1}(\ell_j-z)\le\mu((z,\ell_j))\longrightarrow0 .
\end{equation}

\smallskip
\noindent\emph{Step 3. Exclusion of accumulation.}
Reflecting if necessary, we may assume that critical points accumulate at $z$ from the left. Write $\delta=f'_+(z)-f'_-(z)\ge0$. If $\Sigma$ does not accumulate there from
the right, let $q_+$ be the polynomial representing $f$ on a right neighborhood $[z,z+\epsilon)$.
Evaluating the discriminant at $z$ gives
\begin{equation*}
 \Disc(q_+-p_i)=(\delta+u_i)^2+2(a_i-q_{+}'')e_i .
\end{equation*}
For large $i$, this exceeds $\delta^2$ since $u_i>0$ and $a_i\uparrow\infty$. By \eqref{eq:rigidity-errors}, it also converges to $\delta^2$, which is impossible in the discrete set $N^{-2}\Z$.

It remains to exclude the two-sided accumulation case. Set $H_{ij}=q_j-p_i$.
At $z$, this polynomial has value $e_i-d_j$ and derivative 
$\delta+u_i+v_j$. Therefore
\begin{equation}\label{eq:rigidity-cross}
 \begin{aligned}
 \Disc(H_{ij})
   &=(\delta+u_i+v_j)^2-2(b_j-a_i)(e_i-d_j)\\
   &\le(\delta+u_i+v_j)^2+2b_jd_j+2a_ie_i .
 \end{aligned}
\end{equation}
The upper bound tends to $\delta^2$ as $\min(i,j)\to\infty$. Since the lattice $N^{-2}\Z$ has a smallest element above $\delta^2$, so for all sufficiently large $i,j$ we have $\Disc(H_{ij})\le\delta^2$. In particular,
\begin{equation}\label{eq:bj-ai}
 2(b_j-a_i)H_{ij}(z)
 =H_{ij}'(z)^2-\Disc(H_{ij})>0 ,
\end{equation}
since $H_{ij}'(z)>\delta$.

For each sufficiently large $i$, take the unique $j=j(i)$ such that $b_j<a_i<b_{j+1}$. Such an index $j$ exists by \eqref{eq:bj-ai}, and $j(i)\to\infty$. We then have $H_{ij}(z)<0$ and
$H_{i,j+1}(z)>0$. By \eqref{eq:right-square-difference}, we have $H_{ij}(\ell_j)=H_{i,j+1}(\ell_j)$. Since $H_{i,j+1}^\prime(z)>\delta\ge0$ and $H_{i,j+1}$ has positive curvature, this polynomial is strictly increasing on $[z,\ell_j]$. The negative curvature of $H_{ij}$ gives $H^\prime_{ij}(t)< H_{ij}^\prime(z)=\delta+u_i+v_j$ for every $t\in (z,\ell_j)$. We obtain
\begin{equation*}
 0<H_{i,j+1}(z)<H_{i,j+1}(\ell_j)=H_{ij}(\ell_j)= H_{ij}(z)+\int_{z}^{\ell_j}H_{ij}^\prime(t)dt<(\delta+u_i+v_j)(\ell_j-z).
\end{equation*}
It follows from \eqref{eq:rigidity-right} that
\begin{equation}\label{eq:lattice-element-zero}
    0<(b_{j+1}-b_j)H_{ij}(\ell_j)<(\delta+u_i+v_j)(b_{j+1}-b_j)(\ell_j-z)\longrightarrow 0.
\end{equation}
Adding $\lambda(t-c)^2$ to a quadratic polynomial $H$ changes its discriminant by $-4\lambda H(c)$, as we can see by evaluating the discriminant at $c$. We conclude that
\begin{equation*}
 \Disc(H_{ij})-\Disc(H_{i,j+1})
     =2(b_{j+1}-b_j)H_{ij}(\ell_j)\in N^{-2}\Z_{>0},
\end{equation*}
which contradicts \eqref{eq:lattice-element-zero}. Thus $\Sigma$ has no accumulation point in $I$. Such intervals cover $\R$, proving local finiteness. If both tails are polynomial, all critical points lie in a compact interval and hence form a finite set.
\end{proof}

\begin{remark}\label{rem:denominador}
The common denominator hypothesis in Theorem~\ref{thm:rigidity} is important, even when all the local polynomials are affine, as the following counterexample shows.

By inner regularity, choose a compact set
$F\subset(0,1)\setminus\Q$ of positive Lebesgue measure and set
\begin{equation*}
    f(x)=\int_F\max\{x-t,0\}\,dt.
\end{equation*}
Then $f$ is convex and continuously differentiable, with $f'(x)=|F\cap(-\infty,x)|$. In particular, $f$ is affine on each component of $\R\setminus F$, and hence on both tails and in a neighborhood of every rational point. By the Lebesgue differentiation theorem \cite[Theorem~7.7]{Rudin:RealComplexAnalysis}, almost every point of $F$ is a Lebesgue point. Let $x\in F$ be a Lebesgue point of $\mathbf{1}_F$.
Then
\begin{equation*}
    \frac{f'(x\pm h)-f'(x)}{\pm h}
    =\frac1h\int_0^h\mathbf{1}_F(x\pm t)\,dt
    \longrightarrow 1
    \qquad\text{as $h\to0^{+}$}.
\end{equation*}
Any polynomial agreeing with $f$ on a one-sided neighborhood of $x$ would have to be affine, forcing the above limit to be zero, a contradiction. Therefore, almost every point of $F$ has no polynomial neighborhood on either side.
\end{remark}
\subsection{Application to Chern degree functions}
\begin{proof}[Proof of Theorem~\ref{thm:surface} and Corollary~\ref{cor:piecewise-poly}]
Put $f=\chd^k_{E,L}$. The polynomial germs at rational points from Theorem~\ref{thm:LR-input} and the semiconvexity from Corollary~\ref{cor:semiconvex} give local finiteness by Theorem~\ref{thm:rigidity}, with $N=2$. For sufficiently large $x$, every nonzero cohomology sheaf $H^j(E)$ lies in $\mathcal T_{-x}$. Thus $H^j_{-x}(E)=H^j(E)$ by \eqref{eq:tilt-sheaves}. For each such sheaf $F$, Serre vanishing for Chern degrees gives $\chd^1_{F,L}(x)=0$ at large rational $x$ \cite[Proposition~3.5(1)]{LahozRojas:ChernDegree}. The difference between the two Chern degrees of $F$ is $D_{-x}(F)$. Formula \eqref{eq:cdf-derived} therefore gives $f(x)=D_{-x}(H^k(E))$ at those $x$.

By duality, $f(x)=\chd^{2-k}_{\mathbb D_XE,L}(-x)$ on $\Q$ \cite[Proposition~3.5(2)]{LahozRojas:ChernDegree}. Applying the same argument to $\mathbb D_XE$ and using continuity, we obtain, for some $M>0$ independent of $k$,
\begin{equation}\label{eq:chern-tails}
    \chd^k_{E,L}(x)=
    \begin{cases}
       D_{-x}(H^k(E)),& x>M,\\
       D_x(H^{2-k}(\mathbb D_XE)),& x<-M .
    \end{cases}
\end{equation}
The same $M$ works in every degree because both complexes have only finitely many nonzero cohomology sheaves. Both tails are therefore polynomial, so Theorem~\ref{thm:rigidity} yields Theorem~\ref{thm:surface}. Every abelian surface over an algebraically closed field satisfies the hypotheses of the latter theorem. The comparison $h^k_{E,L}=\chd^k_{E,L}$ \cite[Theorem~D]{LahozRojas:ChernDegree} and the finite range of degrees in \eqref{eq:cdf-derived} therefore give the asserted finiteness over $\overline K$. The rank functions over $K$ share the same values by \eqref{eq:rank-definition}.
\end{proof}

\begin{remark}[Critical points are quadratic]\label{rem:quadratics}
At a critical point $c$ of $\chd^k_{E,L}$, the polynomials of Theorem~\ref{thm:surface} on the two sides of $c$ are distinct, lie in $\tfrac12\Z[x]_{\le2}$ by Theorem~\ref{thm:LR-input}, and agree at $c$. Thus $c$ is either rational or a quadratic irrational. If $\chd^k_{E,L}$ is differentiable at $c$, then $c$ is a double root of the difference of the two polynomials and is therefore rational. For cohomological rank functions on polarized abelian surfaces over $\mathbb C$ this was proved in \cite[Theorem~A(b)]{Lahoz:PiecewisePolynomial}.
\end{remark}

\section{Bounds on the number of critical points}\label{sec:bound}
Write $\Sigma(f)$ for the critical set of a function $f$. For $E\in\Db(X)$ on a surface as in Theorem~\ref{thm:surface}, put
\begin{equation*}
 S_E=\bigcup_{k\in\Z}\Sigma(\chd^k_{E,L}).
\end{equation*}
This set is finite by Theorem~\ref{thm:surface}. On an abelian surface, after base change to an algebraic closure, this notation agrees with that of Theorem~\ref{thm:sharp-bound} by \cite[Theorem~D]{LahozRojas:ChernDegree}. We first bound $|S_E|$ on abelian surfaces and then on general surfaces.

Recall the notation in Section~\ref{sec:semiconvex}. At positive height $\alpha$, the regularization $f_{\alpha, E}^k$ of $\chd_{E, L}^k$ is defined in \eqref{eq:regularized-def}. We use the partial alternative sums $s_{\alpha, E}^k$ and $s_E^k$ from \eqref{eqn:sumes}, and the auxiliary functions $u_{\alpha, E}^k$ and $u_E^k$ from \eqref{eqn:u}. Combining with \eqref{eqn:f-de-u}, we have
\begin{equation}\label{eq:comparison_critical_sets}
    S_E = \bigcup_{k\in\Z}\Sigma(s^k_{E}) = \bigcup_{k\in\Z}\Sigma(u^k_{E}).
\end{equation}

\subsection{A sharp bound on abelian surfaces}\label{subsec:sharp}

Let $(A,L)$ be a polarized abelian surface over $K$ and let $E\in\Db(A)$. Since $A$ is smooth, $E$ is perfect. Flat base change gives
\begin{equation*}
 \operatorname{Ext}^1_A(E,E)\otimes_K\overline K
 \simeq \operatorname{Ext}^1_{A_{\overline K}}(E_{\overline K},E_{\overline K}).
\end{equation*}
Thus we may work over $\overline K$ to prove the bound. On an abelian surface, the stability conditions of \cite[Theorem~2.6]{LahozRojas:ChernDegree} and the comparison in \cite[Theorem~D]{LahozRojas:ChernDegree} apply in every characteristic.


\begin{proposition}\label{prop:partial-bound}
Let $E\in\Db(A)$ on a polarized abelian surface. Let
\begin{equation*}
 e(V)=\dim\operatorname{Ext}^1(V,V)
\end{equation*}
for any $V\in D^b(A)$ and let $a_j=e(\tau^{\le j}E)$,
where $\tau^{\le j}$ denotes ordinary cohomological truncation. For every $k\in\Z$ and $\alpha>0$ we have
\begin{equation}\label{eq:partial-bound}
 \#\Sigma(s^k_{\alpha,E})\le\frac{a_k-a_{k-2}}2,
 \qquad
 \#\Sigma(s^k_E)\le\frac{a_k-a_{k-2}}2.
\end{equation}
In particular, $\sum_k\#\Sigma(s^k_E)\le e(E)$.
\end{proposition}

To prove Proposition~\ref{prop:partial-bound}, we start with the following lemma.

\begin{lemma}\label{lem:phase-crossing}
On a surface as in Section~\ref{sec:chern}, fix $\alpha>0$ and $t\in\tfrac12+\Z$. For any $V\in D^b(A)$, if all the HN phases of $V$ for $\sigma_{\alpha,-x}$ are strictly greater than $t$, the same holds for $\sigma_{\alpha,-y}$ whenever $y>x$.
\end{lemma}

\begin{proof}
The assertion is clear for $V=0$. For $V\ne0$, write $t=\tfrac12-k$, and assume to the contrary.
The smallest HN phase of $V$ for $\sigma_y=\sigma_{\alpha,-y}$ is a continuous function of $y$ \cite[Proposition~8.1]{Bridgeland:Stability}. Hence there is a minimal real number $x_1>x$ such that the smallest phase of $V$ at $\sigma_{x_1}$ equals $t$. All the $\sigma_y$-HN phases of $V$ are strictly greater than $t$ for $x\le y<x_1$. 

Let $G$ be the last $\sigma_{x_1}$-HN factor of $V$. On the one hand, since $G$ is semistable of phase $t$, we have $D_{\alpha,-x_1}(G)=0$ and $(-1)^kR_{-x_1}(G)=|Z_{x_1}(G)|>0$.
By \eqref{eq:diff_deg_rk}, we have $(-1)^kD_{\alpha,-y}(G)<0$ for $y<x_1$ close to $x_1$.
On the other hand, by Proposition~\ref{prop:hn-weighted-sums}\textup{(ii)}, for such $y$ the $\sigma_y$-HN factors of $G$ are those of $V$, whose phases are close to $t$.
Thus these phases lie in $(t,t+1)=I_k$, and $(-1)^kD_{\alpha,-y}$ is positive on each such factor, as in the proof of Lemma~\ref{lem:finite-alpha}. Hence $(-1)^kD_{\alpha,-y}(G)>0$, a contradiction.
\end{proof}

\begin{lemma}\label{lem:triangle-count}
On an abelian surface every nonzero object $V\in\Db(A)$ satisfies $e(V)\ge2$. For any triangle $G\to F\to Q\xrightarrow{\delta}G[1]$, we have
\begin{equation}\label{eq:triangle-count}
 \operatorname{Hom}(G,Q)=0
 \quad\Longrightarrow\quad e(G)+e(Q)\le e(F).
\end{equation}
\end{lemma}

\begin{proof}
The implication in \eqref{eq:triangle-count} is Mukai's lemma \cite[Corollary~2.8]{Mukai:ModuliBundlesK3}, in the form for triangles given in \cite[Lemma~2.2]{Lahoz:PiecewisePolynomial}. The proof uses Serre duality with Serre functor $[2]$ and applies in every characteristic. The inequality $e(V)\ge2$ follows from \cite[Lemma~4.1]{Polishchuk:BoundaryTStructures}.
\end{proof}

\begin{proof}[Proof of Proposition~\ref{prop:partial-bound}]
Fix $k$ and $\alpha>0$, and put $t=\tfrac12-k$. For each $x$, we have the distinguished triangle
\begin{equation*}
 G_x\longrightarrow E\longrightarrow Q_x\longrightarrow G_x[1],
\end{equation*}
where $G_x$ is the $\sigma_{\alpha, -x}$-HN truncation of $E$ defined in Section~\ref{sec:semiconvex}. In particular, we have $\operatorname{Hom}(G_x,Q_x)=0$, and $s^k_{\alpha,E}(x)=D_{\alpha,-x}(G_x)$ by \eqref{eq:partial-polynomial}.

We will compare several triangles with middle term $E$, as in \cite[Lemma~6.4(b),(c)]{Lahoz:PiecewisePolynomial}. Consider two such triangles, with outer terms $(G,Q)$ and $(G',Q')$,  and suppose that
\begin{equation*}
 \operatorname{Hom}(G,Q)=
 \operatorname{Hom}(G,Q')=
 \operatorname{Hom}(G,Q'[-1])=0.
\end{equation*}
Then $G\to E$ factors uniquely through $G'\to E$. The cone $C$ of $G\to G'$ fits into a triangle $C\to Q\to Q'\to C[1]$ by the octahedral axiom. Thus $\operatorname{Hom}(G,C)=0$ and Lemma~\ref{lem:triangle-count} gives
\begin{equation*}
                       e(G')\ge e(G)+e(C).
\end{equation*}
In particular, the increase is at least two unless the comparison map is an isomorphism.

For $x<y$, these vanishings hold for $(G_x,Q_x)$ and $(G_y,Q_y)$. Indeed, by Lemma~\ref{lem:phase-crossing}, every HN phase of $G_x$ at $y$ is strictly greater than $t$, so HN orthogonality applies. Hence $e(G_x)$ is nondecreasing in $x$.

We next compare with the HN truncation with the ordinary truncations in degrees $k-2$ and $k$. Every sheaf has phases in $(-1,1]$, since its $\mathcal T_{-x}$-part and $\mathcal F_{-x}$-quotient belong to $\Coh^{-x}(A)$ and $\Coh^{-x}(A)[-1]$, respectively. Thus $\tau^{\le k-2}E$ has all phases strictly above $t$, by its ordinary cohomology filtration. Conversely, every semistable object of phase $>t$ lies in $\Coh^{-x}(A)[-j]$ for some $j\le k$, hence has ordinary cohomology in degrees at most $k$. The same holds for $G_x$.

Consequently, the preceding comparison applies to each successive pair in the sequence
\begin{equation*}
               \tau^{\le k-2}E\longrightarrow G_x
                    \longrightarrow\tau^{\le k}E
\end{equation*}
over $E$. We use phase orthogonality for the first comparison and ordinary cohomological orthogonality for the second. We obtain
\begin{equation*}
                       a_{k-2}\le e(G_x)\le a_k .
\end{equation*}
Each level set of $x\mapsto e(G_x)$ is an interval on which $G_x\to E$ is fixed up to isomorphism. By \eqref{eq:partial-polynomial} and continuity, the partial sum agrees with a single polynomial of degree at most two on the closure of each interval. If there are $m$ levels, there are at most $m-1$ distinct finite endpoints. Since successive levels differ by at least two, $m-1\le(a_k-a_{k-2})/2$. This proves the first bound in \eqref{eq:partial-bound}, even if some level sets are singletons.

For the second bound, Proposition~\ref{prop:boundary-convergence} gives $s^k_{\alpha,E}\to s^k_E$ locally uniformly. Around any finite set of distinct critical points of $s^k_E$, choose disjoint compact intervals, each containing one point in its interior. On each interval, polynomials of degree at most two form a closed finite-dimensional subspace of the continuous functions. The limit lies outside this subspace. Hence, for all sufficiently small $\alpha$, each interval contains a critical point of $s^k_{\alpha,E}$ in its interior. The same bound holds for the limit.

Finally $a_j=0$ for $j\ll0$ and $a_j=e(E)$ for $j\gg0$, so
\begin{equation*}
          \sum_k\#\Sigma(s^k_E)
             \le\frac12\sum_k(a_k-a_{k-2})=e(E).
\end{equation*}
\end{proof}

\begin{proof}[Proof of the sharp bound in Theorem~\ref{thm:sharp-bound}]
By \eqref{eq:comparison_critical_sets} and the comparison theorem \cite[Theorem~D]{LahozRojas:ChernDegree},  Proposition~\ref{prop:partial-bound} gives
\begin{equation*}
 |S_E|\le\#\bigcup_k\Sigma(s^k_E)
       \le\sum_k\#\Sigma(s^k_E)\le e(E).
\end{equation*}

To prove sharpness over $K$, let $A=B_1\times B_2$ be a product of elliptic curves over $K$. Take $L=\OO_{B_1}(0)\boxtimes\OO_{B_2}(0)$ and $M=\OO_{B_1}\boxtimes\OO_{B_2}(0)$. By \eqref{eq:rank-definition} and K\"unneth's formula, the only nonzero rank functions on the three open intervals separated by $-1$ and $0$ are $h^2_{M,L}$, $h^1_{M,L}$ and $h^0_{M,L}$, respectively. Each equals to $|x(x+1)|$ on its interval. The two critical points attain the bound since $e(M)=2$.

More generally, for $n\ge1$, take $E=\bigoplus_{j=0}^{n-1}(M\otimes L^{3j})$. For $i\ne j$ the off-diagonal $\operatorname{Ext}^1$ group is $H^1(A,L^{3(j-i)})$. On the two elliptic factors, the degrees of these powers are nonzero and have the same sign, so K\"unneth's formula gives vanishing in degree one in every characteristic. Thus $e(E)=2n$.

Since $[b]^*L$ is algebraically equivalent to $L^{b^2}$, we have $h^1_{M\otimes L^{3j},L}(x)=h^1_{M,L}(x+3j)$. Translating the two critical points by $-3j$ gives disjoint pairs. Near each such point, all other summands are polynomial, so the point remains critical for the sum. Thus $|S_E|=2n=e(E)$. In fact all these points are already critical for $h^1_{E,L}$.
Compare \cite[Examples~2.3 and~6.7]{Lahoz:PiecewisePolynomial}.
\end{proof}

\begin{remark}[Chern degree functions of morphisms]\label{rem:morfismes}
Let $(X,L)$ be as in Theorem~\ref{thm:surface} and let $E\xrightarrow{f}F\to G\to E[1]$ be a distinguished triangle in $\Db(X)$.
For $x\in\Q$, let $\mathcal U_x$ and $\mathcal V_x$ consist of the objects of $\Coh^{-x}(X)$ whose $\nu_{0,-x}$-HN slopes are all nonnegative and all strictly negative, respectively.
HN orthogonality and the HN filtration cut at slope zero give a torsion pair $(\mathcal U_x,\mathcal V_x)$ on $\Coh^{-x}(X)$. Let $\mathcal B_x=\langle\mathcal V_x[1],\mathcal U_x\rangle$ be the tilted heart and let $H^k_{\mathcal B_x}$ be its cohomology functors. By the analogue of \eqref{eq:tilt-sheaves} for this tilt, $H^k_{\mathcal B_x}(E)$ is an extension of the $\mathcal U_x$-part of $H^k_{-x}(E)$ by the shifted $\mathcal V_x$-quotient of $H^{k-1}_{-x}(E)$. Hence $\chd^k_{E,L}(x)=D_{-x}\bigl(H^k_{\mathcal B_x}(E)\bigr)$ by \eqref{eq:cdf-derived}.
In analogy with the cohomological rank function of a morphism \cite[\S2]{JiangPareschi:CohomologicalRankFunctions}, we define
\begin{equation*}
 \chd^k_{f,L}(x)=D_{-x}\!\left(\operatorname{im} H^k_{\mathcal B_x}(f)\right),
\end{equation*}
where the image is taken in $\mathcal B_x$.
The long exact sequence associated with the cohomology functors $H^k_{\mathcal B_x}$ and the additivity of $D_{-x}$ give $\chd^k_{f,L}+\chd^{k-1}_{f,L}=\chd^k_{E,L}-\chd^{k-1}_{G,L}+\chd^{k-1}_{F,L}$ on $\Q$.
Taking the alternating sum of these identities up to degree $k$ gives
\begin{equation*}
 \chd^k_{f,L}=(-1)^k\bigl(s_E^k-s_F^{k-1}+s_G^{k-1}\bigr).
\end{equation*}
Thus $\chd^k_{f,L}$ extends to a continuous function on $\R$ which, by Theorem~\ref{thm:surface}, has finitely many critical points and is a polynomial of degree at most two on each complementary interval.

For a polarized abelian surface $(A,L)$ over any field $K$, we compute Chern degrees over $\overline K$.
For $x=a/b$ as in \eqref{eq:rank-definition}, choose a common general twist for $E$, $F$ and $G$. Applying the same argument to the long exact sequence of hypercohomology and using \cite[Theorem~D]{LahozRojas:ChernDegree}, we find that $\chd^k_{f,L}(x)$ is $b^{-4}$ times the generic rank of the induced map $\mathbb H^k(A_{\overline K},E_x)\to\mathbb H^k(A_{\overline K},F_x)$.
With $e$ and $a_j$ as in Proposition~\ref{prop:partial-bound}, we know from its proof that $0\le a_{k-2}\le a_k\le e(E)$. Put $e(f)=e(E)+e(F)+e(G)$. Applying the bounds in \eqref{eq:partial-bound} to $E$, $F$ and $G$, we obtain
\begin{equation*}
 \#\Sigma(\chd^k_{f,L})\le\frac{e(f)}{2}\quad(k\in\Z),\qquad
 \#\bigcup_{k\in\Z}\Sigma(\chd^k_{f,L})
 \le\sum_{k\in\Z}\#\Sigma(\chd^k_{f,L})\le e(f).
\end{equation*}
\end{remark}

\subsection{An effective bound on surfaces}\label{subsec:effective}
We now return to a surface $(X,L)$ as in Theorem~\ref{thm:surface}. The following example explains why we need different numerical data.

\begin{remark}[Rigid bundles on the projective plane]\label{rem:P2}
Take $X=\mathbb P^2$, $L=\OO_X(1)$ and $E=\bigoplus_{j=1}^n\OO_X(j)$.
Then $\operatorname{Ext}^1(E,E)=0$ since $H^1(X,\OO_X(m))=0$ for every $m\in\Z$.
Twisting the formula for $\OO_X$ in \cite[Example~3.3]{LahozRojas:ChernDegree} by $L^j$
and using additivity under direct sums, we obtain
\begin{equation*}
    \chd^0_{\OO_X(j),L}(x)=\tfrac12\max\{x+j,0\}^2,\qquad
 \chd^0_{E,L}(x)=\tfrac12\sum_{j=1}^n\max\{x+j,0\}^2 .
\end{equation*}
Thus $\chd^0_{E,L}$ has exactly $n$ critical points $-1,\ldots,-n$. The same computation gives $\chd^1_{E,L}=0$ and
$\chd^2_{E,L}(x)=\tfrac12\sum_{j=1}^n\max\{-x-j,0\}^2$. Hence $S_E=\{-1,\ldots,-n\}$.
\end{remark}

For the rest of this subsection, fix $E\in\Db(X)$ and put $F_j=H^j(E)$ and $T_j=\operatorname{tors}F_j$, the torsion subsheaf of $F_j$. As in Theorem~\ref{thm:fita-intro}, write
\begin{equation*}
 \ell=L^2,\qquad r_E=\sum_j\rk F_j,\qquad d_E=\sum_j L\cdot c_1(T_j).
\end{equation*}
We first bound the number of critical points in terms of these invariants and the length of an interval containing $S_E$. We then obtain such an interval from presentations of the cohomology sheaves of $E$ and $\mathbb D_XE$.
The counting argument distinguishes corners, where the first derivative jumps, from tangencies, where the second derivative changes.

\begin{lemma}\label{lem:count}
Let $a<b$ be integers and let $u$ be a continuous convex function on $[a,b]$ with finitely many polynomial pieces, each of the form \eqref{eq:piece-lattice}. Put $M=u'_-(b)-u'_+(a)$. Then $u$ has at most $2M^2$ critical points in $(a,b)$.
\end{lemma}
\begin{proof}
Let $\rho$ be the ordinary second derivative on the open pieces, and put $j_c=u'_+(c)-u'_-(c)$ at each interior critical point $c$. On $(a,b)$ the distributional second derivative and its total mass are given by
\begin{equation*}
 u''=\rho\,dt+\sum_c j_c\,\delta_c,\qquad
 M=\int_a^b\rho(t)\,dt+J,\qquad J=\sum_c j_c .
\end{equation*}
Convexity gives $\rho\ge0$ and $j_c\ge0$. Both endpoint slopes are integers by \eqref{eq:piece-lattice}, so $M$ is a nonnegative integer. If $M=0$, then $u$ is affine. Assume $M\ge1$.

\smallskip
\noindent\emph{Step 1. Corners and tangencies.}
At an interior critical point $c$, subtract the polynomial on the left from the one on the right. The difference $P(x)=\tfrac12 Ax^2+Bx+\tfrac12 C$ satisfies $P(c)=0$ and $P'(c)=j_c$. Thus
\begin{equation*}
 j_c^2=(Ac+B)^2=B^2-AC\in\Z.
\end{equation*}
Each nonzero jump is at least one, so there are at most $J$ corners.

At a differentiable critical point, the difference is $\tfrac12 A(x-c)^2$
with $A\ne0$. Thus $c=-B/A=p/q$ in lowest terms with $q>0$, and $q^2$
divides $A$ since $Ac^2=C$. By convexity the second derivatives on both
sides are nonnegative. They differ by at least $q^2$ in absolute value,
so $\rho\ge q^2$ on at least one side of $c$.

\smallskip
\noindent\emph{Step 2. Curvature near a tangency.}
Fix a critical point $c=p/q$ at which the function is differentiable. The reflection $x\mapsto-x$ preserves both \eqref{eq:piece-lattice} and $M$, so we may assume that the curvature is greater on the right.
Let $(c,d)$ be the largest interval to the right of $c$ on which $\rho\ge q^2$ almost everywhere, and put $\lambda=q^2(d-c)$.
If $d=b$, then $b-c\ge1/q$ because $b$ is an integer. Hence $\lambda\ge q$.

If $d<b$, let $Q$ be the polynomial representing the function immediately to the right of $d$. Maximality gives $0\le Q''<q^2$. On $(c,d)$ the measure $(u-Q)''$ dominates $(q^2-Q'')\,dt$. Thus $w=u-Q$ is strictly convex on $[c,d]$, with $w(d)=0$ and $w'_-(d)\le0$. In particular $w(c)>0$. By \eqref{eq:piece-lattice}, both $2q^2u(c)$ and $2q^2Q(c)$ are integers, so $2q^2w(c)\ge1$.
For almost every $t\in(c,d)$ we have $Q'(t)\le Q'(d)=u'_+(d)$ and $u'(t)-u'_+(c)\ge q^2(t-c)$. It follows that
\begin{equation*}
 -w'(t)=Q'(t)-u'(t)\le u'_+(d)-u'(t)\le M-q^2(t-c).
\end{equation*}
Integrating from $c$ to $d$ gives
\begin{equation*}
 1\le 2q^2 w(c)\le 2M\lambda-\lambda^2 .
\end{equation*}
In either case, $\lambda>1/(2M)$. If $M=1$, then $\lambda\ge1$, since for $d<b$ the last inequality gives $(\lambda-1)^2\le0$.

This settles the case $M=1$. Indeed, if there is a tangency, the associated interval accounts for the entire variation. Thus $J=0$, $\rho=q^2$ almost everywhere on the interval and $\rho=0$ almost everywhere outside it. In the absence of slope jumps, adjacent pieces of the same curvature coincide. Only the two endpoints of the interval can therefore be critical. If there is no tangency, Step~1 suffices.

\smallskip
\noindent\emph{Step 3. Counting overlaps.}
Assume $M\ge2$ and let $\mathcal C$ be the set of interior tangencies. For each $c=p/q\in\mathcal C$ written in lowest terms, take the adjacent open interval $I_c$ of length $1/(2Mq^2)$ on the side chosen in Step~2. Thus $\rho\ge q^2$ almost everywhere on $I_c$. If $I_c$ and $I_{c'}$ overlap for $c\ne c'$ and $c'=p'/q'$ with $q'\ge q$,
then
\begin{equation*}
 \frac1{qq'}\le |c-c'|<\frac1{2M}\left(\frac1{q^2}+\frac1{(q')^2}\right).
\end{equation*}
Thus $q'/q+q/q'>2M$, so $q'/q>\gamma=M+\sqrt{M^2-1}$.
For almost every $t$ in the union of these intervals, consider points $c$ such that $t\in I_c$. List their denominators in increasing order as $q_1<\cdots<q_s$. Then $q_s^2\le\rho(t)$, and successive denominators grow by a factor
greater than $\gamma$. It follows that
\begin{equation*}
 \sum_{i=1}^s q_i^2\le q_s^2\sum_{j=0}^{s-1}\gamma^{-2j}
 \le\frac{\rho(t)}{1-\gamma^{-2}}.
\end{equation*}
Writing $q_c$ for the denominator of $c$, we integrate this estimate to obtain
\begin{equation*}
 \frac{\#\mathcal C}{2M}
 =\sum_{c\in\mathcal C}q_c^2|I_c|
 =\int_a^b\sum_{c:\,t\in I_c}q_c^2\,dt
 \le\frac{M-J}{1-\gamma^{-2}}.
\end{equation*}
Adding the corners gives
\begin{equation*}
 \#\bigl(\Sigma(u)\cap(a,b)\bigr)
 \le J+\frac{2M(M-J)}{1-\gamma^{-2}}
 \le 2M^2+\frac{2M^2}{\gamma^2-1}<2M^2+1.
\end{equation*}
The last inequality follows from $\gamma^2-1=2M^2+2M\sqrt{M^2-1}-2>2M^2$ for $M\ge2$. Since the count is an integer, it is at most $2M^2$.
\end{proof}

\begin{proposition}\label{prop:count}
    If $a<b$ are integers and $S_E\subset[a,b]$, then
\begin{equation*}
    \#\bigl(S_E\cap(a,b)\bigr)\le 2\bigl(d_E+\ell r_E(b-a)\bigr)^2.
\end{equation*}
In particular, a torsion sheaf $T$ satisfies $|S_T|\le 2(L\cdot c_1(T))^2$.
\end{proposition}

\begin{proof}
It suffices to count the critical points of the convex functions $u_E^k$ of Corollary~\ref{cor:semiconvex}, in view of \eqref{eq:comparison_critical_sets}.
By \eqref{eq:tilt-sheaves} and \eqref{eqn:u-alpha}, the functions $u_{\alpha,E}^k$ vanish outside a fixed finite range of values of $k$. The same holds for their limits $u_E^k$ by Proposition~\ref{prop:boundary-convergence}.

Each Chern degree function has finitely many pieces by Theorem~\ref{thm:surface}. Applying Theorem~\ref{thm:LR-input} at a interior rational point of each piece gives a polynomial of the form \eqref{eq:piece-lattice}. The same holds for $u_E^k$, since \eqref{eqn:u} expresses it as a signed sum of Chern degree functions and a polynomial of the form \eqref{eq:piece-lattice}.

Put $M_k=(u_E^k)'_-(b)-(u_E^k)'_+(a)\ge0$ and $U=\sum_k u_E^k$. Lemma~\ref{lem:count} gives
\begin{equation}\label{eq:count-variation}
 \#\bigl(S_E\cap(a,b)\bigr)
 \le 2\sum_k M_k^2\le 2\Bigl(\sum_k M_k\Bigr)^2,\qquad
 \sum_k M_k=U'_-(b)-U'_+(a).
\end{equation}
To estimate this last difference, we first work on a larger interval and then subtract the contributions of the two tails.

Summing \eqref{eqn:f-de-u} gives
\begin{equation*}
 2U(x)=\sum_k\chd^k_{E,L}(x)+\sum_j D_{-x}(F_j).
\end{equation*}
Since $S_E\subset[a,b]$, the two polynomial formulas in \eqref{eq:chern-tails} hold for all $x>b$ and $x<a$, respectively.
At the generic point, derived duality just dualizes the cohomology vector spaces and reverses their degrees, so $r_{\mathbb D_XE}=r_E$. It follows that
\begin{equation*}
 U''(x)=\ell r_E\qquad (x<a\ \text{or}\ x>b).
\end{equation*}

Choose $s<a$ sufficiently negative and $t>b$ sufficiently positive that $F_j/T_j\in\mathcal F_{-s}$ and $F_j\in\mathcal T_{-t}$ for every $j$.
By \eqref{eq:tilt-sheaves}, the torsion decompositions at $s$ and $t$ give
\begin{equation*}
 H^{-1}(H^{j+1}_{-s}(E))=F_j/T_j,\qquad H^0(H^j_{-t}(E))=F_j.
\end{equation*}
Set $U_\alpha=\sum_k u_{\alpha,E}^k$. Summing \eqref{eqn:pendents} at these points yields
\begin{equation*}
 \sum_j R_{-s}(F_j/T_j)\le (U_\alpha)'_+(s),
 \qquad (U_\alpha)'_-(t)\le\sum_j R_{-t}(F_j).
\end{equation*}
To pass to the limit, we use convexity to obtain, for $0<h<(t-s)/2$,
\begin{equation*}
 (U_\alpha)'_+(s)\le\frac{U_\alpha(s+h)-U_\alpha(s)}h,\qquad
 \frac{U_\alpha(t)-U_\alpha(t-h)}h\le (U_\alpha)'_-(t).
\end{equation*}
Let $\alpha\to0$ using Proposition~\ref{prop:boundary-convergence} and then let $h\to0^+$. The bounds on $U'(s)$ and $U'(t)$ give
\begin{equation*}
 U'(t)-U'(s)\le\sum_j\bigl(R_{-t}(F_j)-R_{-s}(F_j/T_j)\bigr)
 =d_E+\ell r_E(t-s).
\end{equation*}
Convexity and the constant second derivative on the two tails now give
\begin{equation*}
 \sum_k M_k\le U'_+(b)-U'_-(a)
 =U'(t)-U'(s)-\ell r_E\bigl((t-b)+(a-s)\bigr)
 \le d_E+\ell r_E(b-a).
\end{equation*}
Now apply \eqref{eq:count-variation}. For a torsion sheaf $T$, choose $a,b$ so that $S_T\subset(a,b)$ and use $r_T=0$.
\end{proof}

\begin{proof}[Proof of Theorem~\ref{thm:fita-intro}]
Put $a=-n_-$ and $b=n_+$. For each nonzero cohomology sheaf $F=H^j(E)$, write the given presentation as
\begin{equation*}
 V_1\longrightarrow V_0\longrightarrow F\longrightarrow0,
 \qquad V_i=\OO_X(-n_i L)^{\oplus m_i}.
\end{equation*}
Fix a rational $x>b$. Each nonzero $V_i$ is semistable of slope $-n_i>-x$, so $V_i\in\mathcal T_{-x}$. The sheaves $F$ and $\ker(V_0\to F)$ are quotients of $V_0$ and $V_1$, respectively, and hence also belong to $\mathcal T_{-x}$.
The short exact sequence with middle term $V_0$ is therefore exact in $\Coh^{-x}(X)$.

For any $W\in\Coh^{-x}(X)$, Lemma~\ref{lem:hn-maximum} gives
\begin{equation*}
 \chd^1_{W,L}(x)=\chd^0_{W,L}(x)-D_{-x}(W)
 =-\min_{W\twoheadrightarrow Q}D_{-x}(Q),
\end{equation*}
where the minimum is taken over all quotient in the tilted heart, including the zero quotient. Twisting the formula in  \cite[Example~3.3]{LahozRojas:ChernDegree} and using additivity under direct sums, we obtain
$\chd^1_{V_0,L}(x)=m_0\chd^1_{\OO_X,L}(x-n_0)=0$.
Every quotient of $F$ in this heart is also a quotient of $V_0$, so $\chd^1_{F,L}(x)=0$.

It follows from \eqref{eq:tilt-sheaves} that $H^k_{-x}(E)=H^k(E)$ for all $k$. Hence \eqref{eq:cdf-derived} gives the first formula in \eqref{eq:chern-tails} for every rational $x>b$. Applying the same argument to $\mathbb D_XE$ and using duality \cite[Proposition~3.5(2)]{LahozRojas:ChernDegree} gives the second formula for rational $x<a$. By continuity the formulas hold on $[b,\infty)$ and $(-\infty,a]$, respectively. Thus $S_E\subset[a,b]$.
Proposition~\ref{prop:count} bounds the number of critical points in $(a,b)$. Including the two endpoints gives
\begin{equation*}
 |S_E|\le 2\bigl(d_E+\ell r_E(n_++n_-)\bigr)^2+2.\qedhere
\end{equation*}
\end{proof}

\begin{remark}[Choosing the presentation bounds]\label{rem:interval}
For a sheaf $F$, ampleness gives a globally
generated twist of $F$. Repeat the construction for the kernel of the resulting surjection onto $F$.
If $L$ defines an embedding $\iota\colon X\hookrightarrow\mathbb P^N$, let $m_+,m_-$ be the upper bounds for the regularities of the sheaves $\iota_*H^j(E)$ and $\iota_*H^j(\mathbb D_XE)$, respectively. Take $n_\pm=m_\pm+1$, increasing them if necessary to ensure that $-n_-<n_+$.

Indeed, for an $m$-regular $\mathcal F=\iota_*F$, the evaluation map $H^0(\mathcal F(m))\otimes\OO_{\mathbb P^N}(-m)\to\mathcal F$ is surjective \cite[Tag~08A8]{Stacks:Project}. Its kernel is $(m+1)$-regular by the cohomology sequence and surjectivity on global sections after twisting by $m$. Evaluating the kernel in degree $m+1$ and using right exactness of pullback to $X$ gives a presentation of $F$ with $n_0=m$ and $n_1=m+1$.
\end{remark}

\section{A rank function with infinitely many critical points}\label{sec:counterexample}

\subsection{A sheaf on the theta divisor of a Jacobian}\label{subsec:theta}

The sheaf in Theorem~\ref{thm:jacobian} is supported on a smooth surface. Its rank function uses the multiplication maps of the ambient abelian threefold. We choose the surface so that inversion acts on it by residual intersection with a line. This will give one of the two symmetries of the rank function.

Let $C$ be a smooth complex plane quartic, $A=J(C)$ its Jacobian, and $Y=\Sym^2(C)$ its symmetric square. Choose a theta characteristic $\kappa$ on $C$, so that $\kappa^{\otimes2}\simeq\omega_C$. The map
\begin{equation*}
 i\colon Y\longrightarrow A,\qquad
 D\longmapsto\OO_C(D)\otimes\kappa^{-1}
\end{equation*}
has image $\Theta=W_2(C)-\kappa$, a divisor defining the principal polarization by Riemann's theorem on $W_{g-1}$ \cite[Chaps.~I and~VI]{ACGH:GeometryCurves}.

The curve $C$ is nonhyperelliptic, so every effective divisor $D$ of degree two satisfies $h^0(C,\OO_C(D))=1$. Thus $i$ is injective on points. Its dual differential at $D$ is the restriction of canonical differentials to $D$, which is surjective because the canonical plane embedding separates subschemes of length two. Hence $i$ is a proper injective immersion and identifies $Y$ with $\Theta$. Put $L=\OO_A(\Theta)$ and $\theta=c_1(L)$. We write divisors on $Y$ additively and write $K_Y$ for a canonical divisor, so that $\OO_Y(K_Y)\simeq i^*L$ by adjunction.

Fix $p\in C$ and let $E_p=p+C\subset Y$. To describe the action of inversion on the divisor defining $G$, write
\begin{equation}\label{eq:jac-sheaf}
 B_p=K_Y-2E_p,\qquad M=5K_Y-6E_p=3B_p+2K_Y,\qquad G=i_*\OO_Y(M).
\end{equation}
Riemann--Roch on $C$ gives $h^0(C,\omega_C(-D))=h^0(C,\OO_C(D))=1$. Since $\kappa^{\otimes2}\simeq\omega_C$, inversion on $A$ restricts to the involution $\sigma$ of $Y$ sending $D$ to the unique effective divisor in $|K_C-D|$.
\begin{lemma}\label{lem:jac-residual}
We have
\begin{equation*}
 E_p+\sigma^*E_p\sim K_Y,\qquad \sigma^*B_p\sim-B_p.
\end{equation*}
\end{lemma}
\begin{proof}
We use the convention that $\mathbb P(V)$ parametrizes one-dimensional quotients of $V$. The Gauss map $\mathcal G\colon \Theta\rightarrow \mathbb P(H^0(K_C)^\vee)$ of $\Theta$ sends a divisor $D=z+w\in \Theta=\Sym^2(C)$ to its secant line in the canonical plane $\mathbb P(H^0(K_C))$, with the tangent line used when $D$ is a double point. In fact, the conormal direction at $D$ is the line of canonical differentials vanishing on $D$ \cite[Chap.~I]{ACGH:GeometryCurves}. The pullback of the tautological line subbundle $\OO(-1)$ on the dual plane is the conormal bundle $\OO_Y(-K_Y)$. Hence the pencil of lines through $p\in C$, viewed as a hyperplane $H_p$ in the dual plane, pulls back to a divisor of class $K_Y$. A line section of $C$ has the form $D+\sigma D$, so the support of $\mathcal G^*H_p$ is $E_p\cup\sigma^{-1}E_p$.

A general line in the pencil meets $C$ in four distinct points, one of which is $p$. Near such a line the Gauss map has six local inverse branches, one for each pair of points. Along the pencil, the pairs containing $p$ belong to $E_p$, and the complementary pairs belonging to $\sigma^{-1}E_p$. Thus $E_p$ and $\sigma^{-1}E_p$ are distinct components, and both have multiplicity one. This proves the first relation. The second follows from $B_p=K_Y-2E_p$.
\end{proof}

Let $\Delta\subset Y$ be the curve of divisors $2z$. The intersection numbers needed below are
\begin{equation}\label{eq:jac-intersections}
 K_Y^2=6,\quad K_Y E_p=3,\quad E_p^2=1,\qquad
 K_Y\Delta=12,\quad E_p\Delta=2,\quad \Delta^2=-8.
\end{equation}
Indeed, $K_Y^2=\Theta^3=6$ for a principal polarization. For $q\ne p$, the algebraically equivalent curves $E_p,E_q$ meet transversely at $p+q$, and adjunction on $E_p\simeq C$ then gives $K_Y E_p=3$.

Under the quotient map $C\times C\to Y$, the pullback of $\Delta$ is twice the diagonal, whose self-intersection is $2-2g(C)=-4$. The pullback of $E_p$ is the sum of the two coordinate fibers through $(p,p)$, each meeting the diagonal once. The projection formula gives $\Delta^2=-8$ and $E_p\Delta=2$, and adjunction on $\Delta\simeq C$ gives $K_Y\Delta=12$.

In particular, $B_p\,K_Y=0$ and $B_p^2=-2$. The theta divisor sequence gives $\chi(\OO_Y)=\chi(\OO_A)-\chi(L^{-1})=1$. Let $\chi_F(x)$ denote the Hilbert polynomial of a coherent sheaf $F$ on $(A,L)$, Riemann--Roch on $Y$ now gives
\begin{equation}\label{eq:jac-euler}
 \chi_G(x)
 =1+\tfrac12\bigl(3B_p+(x+2)K_Y\bigr)\bigl(3B_p+(x+1)K_Y\bigr)
 =3x^2+9x-2.
\end{equation}

The next lemma gives a vanishing result for flat twists of $G$. We use it to show that the Fourier--Mukai transform of $G$ is a shifted sheaf (Lemma~\ref{lem:jac-transform}).

\begin{lemma}\label{lem:jac-jumps}
For every $P\in\Pic^0(A)$ we have $H^2(A,G\otimes P)=0$. Moreover, $H^0(A,G\otimes P)\ne0$ for at most finitely many $P$.
\end{lemma}
\begin{proof}
The divisor $K_Y-M=-3B_p-K_Y$ has negative intersection with the ample class $K_Y$, even after a flat twist. The first assertion follows by Serre duality on $Y$.

For the second assertion, note that pullback by $\sigma$ permutes the flat twists coming from $A$ and replaces $M$ by $D_p=-3B_p+2K_Y=6E_p-K_Y$. By \eqref{eq:jac-intersections},
\begin{equation*}
 D_p\Delta=0,\qquad (D_p-\Delta)K_Y=0,\qquad (D_p-\Delta)^2=-2.
\end{equation*}
The zero divisor of a nonzero section of a flat twist of $\OO_Y(D_p-\Delta)$ would have $K_Y$-degree zero and would therefore be empty. The line bundle would then be trivial, contradicting the
negative self-intersection computed above. Thus restriction embeds $H^0(Y,\OO_Y(D_p)\otimes i^*P)$ into the space of sections of the restricted line bundle on $\Delta$. This bundle has degree zero, and therefore admits a nonzero section only if it is trivial.

The map $\Delta\simeq C\to A$ sends $z$ to $\OO_C(2z)\otimes\kappa^{-1}$. It is a translate of twice an Abel--Jacobi map, so restriction $\Pic^0(A)\to\Pic^0(\Delta)$ is an isogeny. The relevant twists therefore lie in a single finite fiber.
\end{proof}

\subsection{The rank-two Fourier--Mukai transform}\label{subsec:transform}

Identify $A$ with $\widehat A=\Pic^0(A)$ by the principal polarization $\lambda_L(a)=t_a^*L\otimes L^{-1}$. Let $\mathcal P$ be the normalized Poincar\'e bundle, and write $\Phi=\lambda_L^*\Phi_{\mathcal P}$ for the Fourier--Mukai transform regarded as an endofunctor of $\Db(A)$. Once we rigidify $L$ at the origin, the kernel of the transformation is $m^*L\otimes p_1^*L^{-1}\otimes p_2^*L^{-1}$, where $m$ denotes addition and $p_1,p_2$ are the projections. The kernel is symmetric in the two factors, so Mukai inversion gives $\Phi^2\simeq[-1]_A^*[-3]$ \cite[Theorem~2.2]{Mukai:Duality}.

Lemma~\ref{lem:jac-transform} identifies the transform of $G$ with a shift of a rank-two reflexive sheaf $Q$. The relation between $Q$ and its ordinary dual yields the second symmetry of $h$ via \eqref{eq:jac-rankdual}.

\begin{lemma}\label{lem:jac-transform}
We have
\begin{equation}\label{eq:FM-transform-G}
    \Phi G\simeq Q[-1],\quad \Phi Q\simeq[-1]_A^*G[-2],
\end{equation}
for a reflexive sheaf $Q$ of rank two, whose Chern character in $H^{2*}(A,\Q)$ lies in the span of $1,\theta,\theta^2/2,\theta^3/6$, and has coordinates $(2,3,-1,0)$ in this ordered basis. Moreover,
\begin{equation}\label{eq:jac-wedge}
 Q^*=\mathcal H\!om_A(Q,\OO_A)\simeq Q\otimes(\det Q)^{-1},
 \qquad \det Q\simeq L^3\otimes P
\end{equation}
for some $P\in\Pic^0(A)$.
\end{lemma}
\begin{proof}
The family on $A\times A$ defining $\Phi G$ is flat over the second factor, and its derived fiber over $a$ after pushforward is $\mathbf R\Gamma(A,G\otimes P_{\lambda_L(a)})$ by base change. Since $G$ is supported on $Y$, these fibers have no cohomology above degree two. By Lemma~\ref{lem:jac-jumps}, their cohomology
vanishes in degree two at every point and in degree zero outside a finite set.

The complex $\Phi G$ is perfect because $A$ is smooth. Over each local ring, we obtain a
minimal bounded free representative by splitting off two-term identity complexes. Its differentials vanish after tensoring with the residue field, so the ranks of its terms equal the dimensions of the corresponding fiber cohomology groups. Thus $\Phi G$ is locally represented by a map $U\to V$ of vector bundles in degrees zero and one. This map has full column rank away from the finite exceptional set, so its kernel, being a generically zero subsheaf of $U$, is zero.

Thus $\Phi G\simeq Q[-1]$ with $Q$ locally free away from that set. Its generic rank is $-\chi_G(0)=2$ by \eqref{eq:jac-euler}.

At each exceptional point, the presentation $0\to U\to V\to Q\to0$ shows that the stalk
has projective dimension at most one over a regular local ring of dimension three. Its depth is at least two by the Auslander–Buchsbaum formula. Hence $Q$ has no torsion supported at the exceptional points and satisfies Serre's condition $S_2$. It is therefore reflexive.

To compute its Chern character, we regard $B_p$ as a cohomology class on $Y$. By Lemma~\ref{lem:jac-residual}, inversion sends $i_*B_p$ to its negative. Since inversion acts trivially on $H^4(A,\Q)$, we have $i_*B_p=0$. The normal bundle of $i$ is $\OO_Y(K_Y)$, so Grothendieck--Riemann--Roch gives
\begin{equation*}
 \ch_1(G)=\theta,\qquad \ch_2(G)=i_*(M-K_Y/2)=\tfrac32\theta^2,\qquad
 \int_A\ch_3(G)=\chi_G(0)=-2.
\end{equation*}
Thus $\ch(G)=(0,1,3,-2)$ in these coordinates. For $n>0$, Mukai's formula for ample line bundle gives $[n]^*\Phi(L^n)\simeq(L^{-n})^{\oplus n^3}$ \cite[Proposition~3.11(1)]{Mukai:Duality}. Indeed, $\lambda_{L^n}=\lambda_L\circ[n]$ and $h^0(A,L^n)=n^3$. Pullback by $[n]$ acts on $H^{2k}(A,\Q)$ by $n^{2k}$, so the cohomological transform sends $e^{n\theta}$ to $n^3e^{-\theta/n}$. Comparing coefficients of powers of $n$ gives the coordinate transformation $(a,b,c,d)\mapsto(d,-c,b,-a)$. The shift in $\Phi G\simeq Q[-1]$ then gives $\ch(Q)=(2,3,-1,0)$.

It follows that $c_1(\det Q)=3\theta$ integrally, since $H^2(A,\Z)$ is torsion-free. This gives the determinant formula in \eqref{eq:jac-wedge}. On the locally free locus the wedge pairing identifies $Q^*$ with $Q\otimes(\det Q)^{-1}$, where $\det Q=(\bigwedge^2 Q)^{**}$. Both sheaves are reflexive, so the isomorphism extends across the finite complement \cite[Tag~\sttag{0EBJ}]{Stacks:Project}.
\end{proof}

\subsection{A recurrence for the critical points}\label{subsec:dynamics}

Write $h^j_F(x)=h^j_{F,L}(x)$ for the rank functions on $(A,L)$ and $h=h^1_G$. We use three consequences of \eqref{eq:rank-definition}. Tensoring by a flat line bundle permutes the general twists. Inversion also preserves rank functions, since it preserves the polarization and permutes those twists. Finally, tensoring $F$ by $L^m$ translates the argument by $m$, since $[b]^*L$ has class $b^2\theta$. These identities and those below can be checked at rational parameters and extended by continuity.

The involution $\sigma$ induces a reflection symmetry of $h$. Indeed, duality for the Cartier divisor embedding $i$ gives $i^!\OO_A\simeq\OO_Y(K_Y)[-1]$. Since $K_Y-M=-3B_p-K_Y\sim\sigma^*(M-3K_Y)$, we obtain
\begin{equation*}
 \mathbb D_A G=\mathbf R\mathcal H\!om_A(G,\OO_A)
 \simeq i_*\OO_Y(K_Y-M)[-1]
 \simeq [-1]_A^*(G\otimes L^{-3})[-1].
\end{equation*}
Serre duality for rank functions \cite[\S2, property~(b)]{JiangPareschi:CohomologicalRankFunctions} and the convention $h^j_{F[k]}=h^{j+k}_F$ now give
\begin{equation}\label{eq:jac-reflection}
 h(x)=h(-3-x).
\end{equation}

To obtain a second symmetry, we pass to $Q$. For $x<0$, the Fourier--Mukai formula of Jiang and Pareschi gives $h^j_F(x)=(-x)^3h^j_{\Phi F}(-1/x)$ since $\chi(L)=1$ \cite[Proposition~2.3]{JiangPareschi:CohomologicalRankFunctions}. For $x>0$, we apply this identity to $\Phi F$ at $-1/x$ in degree $j+3$. Using $\Phi^2F\simeq[-1]_A^*F[-3]$, we obtain $h^j_F(x)=x^3h^{j+3}_{\Phi F}(-1/x)$. Taking $F=G$, we find
\begin{equation}\label{eq:jac-fourier}
 h(x)=
 \begin{cases}
 (-x)^3 h^0_Q(-1/x),&x<0,\\
 x^3 h^3_Q(-1/x),&x>0.
 \end{cases}
\end{equation}
Serre duality in top degrees involves the ordinary dual of $Q$. For $y=a/b$ and $N_\eta=L^{ab}\otimes P_\eta$, we have
\begin{equation*}
 H^3(A,[b]^*Q\otimes N_\eta)^\vee
 \simeq\operatorname{Hom}_A([b]^*Q\otimes N_\eta,\OO_A)
 \simeq H^0(A,[b]^*(Q^*)\otimes N_\eta^{-1}).
\end{equation*}
The last isomorphism uses flatness of $[b]$ and finite presentation of $Q$. Taking normalized generic dimensions and using \eqref{eq:jac-wedge} yields
\begin{equation}\label{eq:jac-rankdual}
 h^3_Q(y)=h^0_{Q^*}(-y)=h^0_Q(-3-y).
\end{equation}
For $0<x<1/3$, put $u=-x/(1-3x)$. Then $u<0$ and $-1/u=1/x-3$. Applying \eqref{eq:jac-rankdual} to \eqref{eq:jac-fourier} at $x$ and using the negative branch at $u$ gives $h(x)=x^3 h^0_Q(1/x-3)=(1-3x)^3h(u)$.

The reflection \eqref{eq:jac-reflection} therefore gives the functional equation
\begin{equation}\label{eq:jac-recurrence}
 h(x)=(1-3x)^3 h\!\left(\frac{10x-3}{1-3x}\right),
 \qquad 0<x<\tfrac13.
\end{equation}

The same formulas determine both germs of $h$ at zero. Riemann--Roch and Lemma~\ref{lem:jac-transform} give $\chi_Q(y)=2y^3+9y^2-3y$. For all sufficiently large $y$, $h^0_Q(y)=\chi_Q(y)$ by Serre vanishing for rational twists and the Euler characteristic identity \cite[\S2, properties (a) and (c)]{JiangPareschi:CohomologicalRankFunctions}. Near zero, \eqref{eq:jac-fourier} and \eqref{eq:jac-rankdual} thus give $(-x)^3\chi_Q(-1/x)$ on the left and $x^3\chi_Q(1/x-3)$ on the right. Expanding these polynomials and using continuity at zero, we obtain
\begin{equation}\label{eq:jac-germs}
 h(x)=
 \begin{cases}
 2-9x-3x^2,&x\le0,\\
 2-9x-3x^2+36x^3,&x\ge0
 \end{cases}
 \qquad (|x|\text{ sufficiently small}).
\end{equation}
The two germs differ because of the change of branch in \eqref{eq:jac-fourier}: as $x$ crosses $0$, the point $-1/x$ jumps from $+\infty$ to $-\infty$.
At the points $x_n$ considered below, $h$ is of class $C^2$, so its distributional second derivative has neither an atom nor a jump in its density there. For a continuous piecewise quadratic function, one of these two phenomena occurs at every critical point.

\begin{proof}[Proof of Theorem~\ref{thm:jacobian}] Let $T(x)=(10x-3)/(1-3x)$ and $S(t)=(t+3)/(3t+10)$, its inverse. The map $S$ is increasing on $[0,\infty)$, and has a unique fixed point $\xi=(\sqrt{13}-3)/2$ in this interval. Since
\begin{equation*}
 S(t)-t=\frac{3(\xi-t)(t+\xi+3)}{3t+10},
\end{equation*}
the sequence $x_n=S^{(n)}(0)$ increases to $\xi$, while $S^{(n)}(1/3)$ decreases to $\xi$. Here $S^{(n)}$ denotes the $n$-fold iterate of $S$.

Write $x_n=p_n/q_n$ in lowest terms with $q_n>0$. Starting from $(p_0,q_0)=(0,1)$, the recursion is
\begin{equation*}
 p_{n+1}=p_n+3q_n,\qquad q_{n+1}=3p_n+10q_n.
\end{equation*}
Its matrix has determinant one, so each new pair is still coprime. We claim that at each $x_n$ the two germs of $h$ are polynomials of degree at most three, and that the right-sided polynomial minus the left-sided one is
\begin{equation}\label{eq:jac-cubic}
 36(q_nx-p_n)^3.
\end{equation}
For $n=0$, this follows from \eqref{eq:jac-germs}. Near $x_{n+1}$, $T$ sends the two sides to the corresponding sides of $x_n$, since $T'(x)=(1-3x)^{-2}>0$. In \eqref{eq:jac-recurrence}, the factor $(1-3x)^3$ clears the denominators in both compositions. Their difference is
\begin{equation*}
 36\bigl((1-3x)(q_nT(x)-p_n)\bigr)^3
 =36(q_{n+1}x-p_{n+1})^3.
\end{equation*}
This proves \eqref{eq:jac-cubic} by induction. In particular, the two polynomials agree through order two at $x_n$, and the third derivative from the right exceeds that from the left by $216q_n^3$. Thus each $x_n$ is a critical point. Every left neighborhood of $\xi$ contains such points, so $h$ cannot agree there with a single polynomial.

It remains to identify the $\operatorname{IT}(0)$-threshold of $G$.
Substituting $S(x)$ into \eqref{eq:jac-recurrence} gives
\begin{equation}\label{eq:jac-inverse}
 h(S(x))=(3x+10)^{-3}h(x), \qquad x\ge -3,
\end{equation}
where the identity at the endpoint follows by continuity. Since $h(0)=2$, we have $h(x_n)>0$ for every $n$, so none of the twists $G\langle x_nL\rangle$ is $\operatorname{IT}(0)$. If $G\langle rL\rangle$ were $\operatorname{IT}(0)$ for some rational $r<\xi$, then so would be $G\langle x_nL\rangle$ for every $x_n>r$ by \cite[Theorem~5.2(a)]{JiangPareschi:CohomologicalRankFunctions}. Thus the threshold is at least $\xi$.

For $y<0$, the negative Fourier--Mukai formula of \cite[Proposition~2.3]{JiangPareschi:CohomologicalRankFunctions} and \eqref{eq:FM-transform-G} give
\begin{equation*}
 h_Q^0(y)=(-y)^3h_{\Phi Q}^0(-1/y)=(-y)^3h^{-2}_{[-1]_A^*G}(-1/y)=0.
\end{equation*}
By continuity $h_Q^0(0)=0$. Equations \eqref{eq:jac-fourier} and \eqref{eq:jac-rankdual} now give
\begin{equation*}
 h(x)=x^3h_Q^0(1/x-3)=0,\qquad x\geq1/3.
\end{equation*}
Since $S([a,\infty))=[S(a),1/3)$ for $a\ge0$, iterating \eqref{eq:jac-inverse}
extends this vanishing to $[S^{(n)}(1/3),\infty)$ for every $n$.
Thus $h$ vanishes on $[\xi,\infty)$ by continuity.

For $x>0$ and $j\ge2$, substituting $\Phi G\simeq Q[-1]$ from
\eqref{eq:FM-transform-G} into the Fourier--Mukai formula preceding
\eqref{eq:jac-fourier} gives
\begin{equation*}
 h_G^j(x)=x^3h_Q^{j+2}(-1/x)=0,
\end{equation*}
since $Q$ is a sheaf on a threefold. Thus for every rational $s>\xi$, the functions $h_G^j$ with $j>0$ all vanish on a left neighborhood of $s$. It follows that
$G\langle sL\rangle$ is $\operatorname{IT}(0)$ by \cite[(4.2)]{Ito:MRegularity}.
This proves that the threshold is $\xi$.
\end{proof}

\begin{remark}[Vanishing order at the threshold]\label{rem:jac-order}
The function $h$ vanishes to order $3/2$ from the left at $\xi$. More precisely,
\begin{equation*}
 0<\liminf_{x\to\xi^-}\frac{h(x)}{(\xi-x)^{3/2}}
 <\limsup_{x\to\xi^-}\frac{h(x)}{(\xi-x)^{3/2}}<\infty.
\end{equation*}
For $-3\le x<\xi$, put $q(x)=1-3x-x^2=(\xi-x)(x+3+\xi)$ and
$\varrho(x)=h(x)/q(x)^{3/2}$. Since $q(S(x))=q(x)/(3x+10)^2$,
\eqref{eq:jac-inverse} implies that $\varrho$ is invariant under $S$, i.e., $\varrho\circ S=\varrho$.
As $G$ is supported on a surface, $h_G^3=0$, so \eqref{eq:jac-euler}
gives $h\ge-\chi_G>0$ on $[-3,0]$. Since $S^{(n+1)}([-3,0])=[x_n,x_{n+1}]$,
$\varrho$ has the same compact range in $(0,\infty)$ on each $[x_n,x_{n+1}]$.
If this range were a singleton, $h$ would be a constant multiple of $q^{3/2}$ on $[0,\xi]$, contrary to \eqref{eq:jac-cubic} at $x_1$, since $q^{3/2}$ is smooth there.
The inequalities now follow from $q(x)/(\xi-x)\to\sqrt{13}$.

In particular, $h(\xi)=h'(\xi)=0$. By the mean value theorem, a finite left second derivative would imply $h(x)=O((\xi-x)^2)$, contradicting the positive lower limit above. For comparison, if a coherent sheaf on a complex abelian surface has an irrational $\operatorname{IT}(0)$-threshold, then its first rank function vanishes linearly from the left \cite[Theorem~F]{Lahoz:PiecewisePolynomial}.
\end{remark}

\begin{proof}[Proof of Corollary~\ref{cor:dimension}]
Let $(A',L')$ be a polarized complex abelian variety of dimension $g-3>0$. On the product with polarization $L\boxtimes L'$ take $G\boxtimes k(0)$, where $k(0)$ is the length-one skyscraper sheaf at the origin of $A'$. Its pull back under $[b]$ is a sheaf of length $b^{2(g-3)}$ on the torsion subgroup $A'[b]$. After any twist by a line bundle, its global sections still has dimension $b^{2(g-3)}$, and its higher cohomology vanishes. Since flat twists on the product are exterior products, K\"unneth's formula at $x=a/b$ gives the generic dimension of the first cohomology group on $A$ multiplied by $b^{2(g-3)}$. Normalizing by $b^{-2g}$ leaves $b^{-6}$, the normalization factor on $A$. Thus the first rank function on the product equals $h$ on the rationals and hence on all of $\R$.
\end{proof}

\subsection{Two consequences}\label{subsec:jac-consequences}

The accumulation at $\xi$ has consequences for continuous ranks and for the existence of boundary $t$-structures.

\smallskip
\noindent\emph{Continuous rank functions.}
Let $X$ be a normal complex projective variety and $a\colon X\to B$ a morphism to an abelian variety of dimension $q>0$ such that $a^*\colon\Pic^0(B)\to\Pic(X)$ is injective.
Let $H$ be an ample line bundle on $B$ and $N$ a line bundle on $X$.
For an integer $d>0$ let $X^{(d)}=X\times_{B,[d]}B$, with projections $\nu_d\colon X^{(d)}\to X$ and $a_d\colon X^{(d)}\to B$.
For $x=e/d^2\in\Q$ put
\begin{equation*}
 \phi_N(x)=\frac1{d^{2q}}\dim H^0\bigl(X^{(d)},\nu_d^*N\otimes a_d^*(H^{e}\otimes P)\bigr),\qquad P\in\Pic^0(B)\text{ general}.
\end{equation*}
This is the \emph{continuous rank function} $h^0_a(X,N_x)$ of Barja, Pardini and Stoppino.
It is independent of the choice of $d$, and it extends to a continuous function on $\R$ \cite[Definition~4.1 and Theorem~4.2]{BarjaPardiniStoppino:LinearSystems}.
The function is piecewise polynomial in all the examples in \cite{BarjaPardiniStoppino:LinearSystems}. The authors ask whether this is always the case \cite[Remark~4.4 and Question~7.7]{BarjaPardiniStoppino:LinearSystems}.

\begin{corollary}\label{cor:jac-BPS}
The continuous rank function $\phi_N$ of the line bundle $N=\OO_Y(M)$ on the surface $Y=\Sym^2(C)$, with respect to $i\colon Y\to A$ and $H=L$, is not piecewise polynomial.
More precisely, the points $x_n$ of Theorem~\ref{thm:jacobian} are critical points of $\phi_N$, and $\phi_N$ does not agree with a polynomial on any left neighborhood of $\xi$.
\end{corollary}

\begin{proof}
The composite $E_p\simeq C\hookrightarrow Y\xrightarrow{i}A$ is a translate of an Abel--Jacobi map, so its pullback on $\Pic^0$ is an isomorphism. In particular $i^*\colon\Pic^0(A)\to\Pic^0(Y)$ is injective, as required in the definition of the continuous rank.
Since $[d]$ is flat, flat base change gives $[d]^*i_*N\simeq a_{d*}\nu_d^*N$. As in \cite[Lemma~7.17]{Lahoz:PiecewisePolynomial}, the projection formula then yields,
\begin{equation*}
 H^0\bigl(Y^{(d)},\nu_d^*N\otimes a_d^*(L^{e}\otimes P)\bigr)\simeq H^0\bigl(A,[d]^*G\otimes L^{e}\otimes P\bigr).
\end{equation*}
For $x=u/v$ with $u,v\in\Z$ and $v>0$, choose $d=v$ and $e=uv$. The two normalizations now agree, so $\phi_N(x)=h^0_G(x)$ by \eqref{eq:rank-definition}. Continuity gives the identity on $\R$.

Theorem~\ref{thm:jacobian} concerns $h=h^1_G$, so we compare $h^0_G$ with $h$ on $[-3,\infty)$.
Since $[b]^*G$ is supported on a surface for every $b$, we have $h^3_G=0$.
For $x<0$ the Fourier--Mukai formula recalled before \eqref{eq:jac-fourier} gives $h^0_G(x)=(-x)^3h^0_{\Phi G}(-1/x)$, which is zero because $\Phi G\simeq Q[-1]$ has vanishing hypercohomology in degree zero after any such pullback and twist.
Thus $h^0_G$ vanishes on $(-\infty,0]$.
Serre duality for rank functions and the description of $\mathbb D_AG$ give $h^2_G(x)=h^0_G(-3-x)$, exactly as for \eqref{eq:jac-reflection}, so $h^2_G$ vanishes on $[-3,\infty)$.
Hence the Euler characteristic identity gives $\phi_N=h^0_G=h+\chi_G$ on $[-3,\infty)$, where $\chi_G$ is the polynomial \eqref{eq:jac-euler}.
The assertions now follow from Theorem~\ref{thm:jacobian}.
\end{proof}

This gives a negative answer to the question of Barja, Pardini and Stoppino for a line bundle on a surface of irregularity three. Indeed, the theta divisor sequence and Serre duality give $H^1(Y,\OO_Y)\simeq H^1(A,\OO_A)$, since $H^j(A,L^{-1})=0$ for $j=1,2$.
For morphisms to abelian surfaces the answer is positive \cite[Corollary~7.18]{Lahoz:PiecewisePolynomial}.

\smallskip
\noindent\emph{Limiting preaisles.}
Let $B$ be a complex abelian variety of dimension $g$.
For $D\in\operatorname{NS}(B)_\Q$ let $V_D$ be a simple semihomogeneous vector bundle with $c_1(V_D)/\rk V_D=D$.
For $\beta\in\operatorname{NS}(B)_\R$, Polishchuk considers the smallest full subcategory $\mathcal U_\beta\subset\Db(B)$ which contains the bundles $V_D\otimes P$, with $P\in\Pic^0(B)$ and $D-\beta$ ample, and which is closed under extensions, under the shift $F\mapsto F[1]$ and under direct summands.
For rational $\beta$ it is the aisle of a bounded $t$-structure, and $\mathcal U_{\beta'}\subset\mathcal U_\beta$ whenever $\beta'-\beta$ is ample \cite[Proposition~2.1(i), \S3.1 and Remark~3.6]{Polishchuk:BoundaryTStructures}.
He conjectures that $\mathcal U_\beta$ is the aisle of a $t$-structure for every real $\beta$, notes the case $g=1$ and proves the case $g=2$ \cite[\S3.1 and Proposition~4.4]{Polishchuk:BoundaryTStructures}.
His proof of piecewise polynomiality on abelian surfaces rests on the following fact, valid in every dimension.
Let $H$ be an ample line bundle on $B$ and $x\in\R$.
For $E\in\Db(B)$ and $k\in\Z$, if $\mathcal U_{x c_1(H)}$ is the aisle of a bounded $t$-structure and $h^k_{E,H}$ is continuous, then $h^k_{E,H}$ agrees with a polynomial on a left neighborhood of $-x$ \cite[Proposition~3.5(i)]{Polishchuk:BoundaryTStructures}.

\begin{corollary}\label{cor:jac-Polishchuk}
On $A=J(C)$, the subcategory $\mathcal U_{-\xi\theta}\subset\Db(A)$ is not the aisle of a $t$-structure.
More generally, for every $g\ge3$ there is a polarized complex abelian variety $(B,H)$ of dimension $g$ such that $\mathcal U_{-\xi c_1(H)}\subset\Db(B)$ is not the aisle of a $t$-structure.
\end{corollary}

\begin{proof}
Let $(B,H)$ be $(A,L)$ or, for $g>3$, the product $(A\times A',L\boxtimes L')$ of the proof of Corollary~\ref{cor:dimension}. Take $E=G$ in the first case and $E=G\boxtimes k(0)$ in the second.
In both cases $h^1_{E,H}=h$.
Put $\beta=-\xi c_1(H)$ and assume that $\mathcal U_\beta$ is the aisle of a $t$-structure.
Choose rational numbers $r>-\xi>r'$.
Then $\mathcal U_{rc_1(H)}\subset\mathcal U_\beta\subset\mathcal U_{r'c_1(H)}$, and the two extreme categories are aisles of bounded $t$-structures.
Thus every object of $\Db(B)$ lies in $\mathcal U_{rc_1(H)}[-n]\subset\mathcal U_\beta[-n]$ and in $\mathcal U_{r'c_1(H)}^{\perp}[n]\subset\mathcal U_\beta^{\perp}[n]$ for $n\gg0$.
Hence the $t$-structure with aisle $\mathcal U_\beta$ is bounded, in particular nondegenerate, and its heart is the category $\mathcal H_\beta=\mathcal U_\beta\cap(\mathcal U_\beta[1])^\perp$ of \cite[(3.1)]{Polishchuk:BoundaryTStructures}.
The function $h^1_{E,H}$ is continuous, so \cite[Proposition~3.5(i)]{Polishchuk:BoundaryTStructures}, applied with $x=-\xi$, gives $\epsilon>0$ and an object $F\in\mathcal H_\beta$ such that
\begin{equation*}
 h^1_{E,H}(-y)=\int_Be^{-y\,c_1(H)}\ch(F)\qquad\text{for }-\xi\le y<-\xi+\epsilon.
\end{equation*}
The right-hand side is a polynomial in $y$.
Thus $h$ agrees with a polynomial on $(\xi-\epsilon,\xi]$, which contradicts Theorem~\ref{thm:jacobian}.
\end{proof}

\appendix
\section{Continuity and semiconvexity of cohomological rank functions in arbitrary dimension and characteristic}\label{sec:appendix}

Let $(A,L)$ be a polarized abelian variety of dimension $g$ over a field $K$. We use the notation of Subsection~\ref{subsec:ranks} and work over $\overline K$ in the proofs.
We prove continuity and semiconvexity in every characteristic without using stability conditions (Proposition~\ref{prop:semiconvexitat}). In particular, the function $h$ of Theorem~\ref{thm:jacobian} is semiconvex. Its cubic germs show why the degree bound in Theorem~\ref{thm:rigidity} matters.
The idea is to reduce to the convexity of $h^0$ for coherent sheaves.

\begin{lemma}\label{lem:convexitat}
For a coherent sheaf $V$, the functions $h^0_V$ and $h^g_V$ extend uniquely to continuous convex functions on $\R$.
\end{lemma}

\begin{proof}
The argument for line bundles in \cite[Lemma~4.6(i)]{BarjaPardiniStoppino:LinearSystems} applies to coherent sheaves in every characteristic.
Finally, Serre duality and flatness of $[b]$ give $h_V^g(x)=h^0_{V^*}(-x)$ for $V^*=\mathcal H\!om_A(V,\OO_A)$.
\end{proof}

\begin{proposition}\label{prop:semiconvexitat}
Let $E\in\Db(A)$ and $k\in \Z$. Then the function $h^k_{E,L}$ on $\Q$ extends uniquely to a continuous semiconvex function on $\R$.
\end{proposition}

The case $g=0$ is immediate, so assume $g\ge1$. We first reduce continuity and semiconvexity of $h^k_E$ to the convexity of cohomological rank functions of degree $0$ in Lemma~\ref{lem:convexitat}.

\begin{lemma}\label{lem:descomposicio}
Let $E\in\Db(A)$, $k\in\Z$ and $n\in\Z$.
There are coherent sheaves $\mathcal K'$ and $\mathcal K''$ on $A$ and
a polynomial $Q$ of degree at most $g$, with $Q''\ge0$ on $(-\infty,n]$, such that, for every rational number $x<n$, we have
\begin{equation*}
 h^k_E(x)=h^0_{\mathcal K'}(-x)+h^0_{\mathcal K''}(-x)-Q(x).
\end{equation*}
\end{lemma}

\begin{proof}
Every coherent sheaf on $A$ is a quotient of a finite direct sum of line bundles $L^{-m}$ with $m\ge\max\{1,n\}$. Thus $E$ admits a bounded-above resolution $\mathcal L^\bullet$ with
$\mathcal L^p=\bigoplus_jL^{-m_{p,j}}$, where $m_{p,j}\ge\max\{1,n\}$.
Indeed, start with a bounded representative $E^\bullet$ and work downwards, choosing $\mathcal L^p$ to surject onto $E^p\times_{E^{p+1}}\ker d_{\mathcal L}^{p+1}$ at each step. The two projections define the map to $E^p$ and the differential to $\mathcal L^{p+1}$. Locally every cycle lifts, and every cycle mapping to a boundary is itself a boundary, so the resulting map is a quasi-isomorphism.
Let $x=a/b<n$ be rational. Since $[b]^*L$ is algebraically equivalent to $L^{b^2}$, the sheaf $\mathcal L^p_x$ is a sum of line bundles algebraically equivalent to $L^{-b^2(m_{p,j}-x)}$. By Mumford's index theorem, these anti-ample line bundles have cohomology only in degree $g$. By the Riemann--Roch theorem, we have
\begin{equation*}
 \dim H^g(A,\mathcal L^p_x)=b^{2g}Q_p(x),\qquad
 Q_p(x)=\chi(L)\sum_j(m_{p,j}-x)^g.
\end{equation*}


Since $[b]$ is flat, $\mathcal L_x^\bullet$ is quasi-isomorphic to $E_x$. Since the global section functor has finite cohomological dimension, we have a strongly convergent spectral sequence
\begin{equation*}
 E_1^{p,q}=H^q(A,\mathcal L_x^p)\ \Longrightarrow\ \mathbb H^{p+q}(A,E_x),
\end{equation*}
by \cite[Theorem~0.3 and Proposition~0.4]{SuslinVoevodsky:BlochKato}.
Only the row $q=g$ can be nonzero, so the sequence degenerates at $E_2$. Writing $V^p=H^g(A,\mathcal L_x^p)$, we obtain $\mathbb H^k(A,E_x)\simeq H^{k-g}(V^\bullet)$.

By Serre duality the differential $V^p\to V^{p+1}$ is dual to the map
$H^0(A,(\mathcal L^{p+1}_x)^\vee)\to H^0(A,(\mathcal L^p_x)^\vee)$.
Let $\mathcal K_p$ be the kernel of
$(\mathcal L^{p+1})^\vee\to(\mathcal L^p)^\vee$. Since $[b]$ is
flat, the kernel of the map on global sections is
$H^0(A,[b]^*\mathcal K_p\otimes L^{-ab}\otimes P_\eta^{-1})$ for $\eta$ general, which has dimension $b^{2g}h^0_{\mathcal K_p}(-x)$.
Hence the differential $V^p\to V^{p+1}$ has rank
$b^{2g}(Q_{p+1}(x)-h^0_{\mathcal K_p}(-x))$.
For $p=k-g$, subtracting the ranks of the two adjacent differentials from $\dim V^p$ and dividing by $b^{2g}$ gives
\begin{equation*}
 h^k_E(x)=h^0_{\mathcal K_p}(-x)+h^0_{\mathcal K_{p-1}}(-x)-Q_{p+1}(x).
\end{equation*}
Take $\mathcal K'=\mathcal K_p$, $\mathcal K''=\mathcal K_{p-1}$ and
$Q=Q_{p+1}$. Each summand $(m_{p+1,j}-x)^g$ is convex for $x\le n$,
so $Q''\ge0$ there.
\end{proof}

\begin{proof}[Proof of Proposition~\ref{prop:semiconvexitat}]
Fix $k$. For each integer $n$, Lemma~\ref{lem:descomposicio} and the convexity result of Lemma~\ref{lem:convexitat} give a continuous extension of $h^k_E$ to $(-\infty,n)$. These extensions agree on overlaps by density of $\Q$, proving the continuity assertion of Subsection~\ref{subsec:ranks}\textup{(\ref{rank:continuity})}.

Choose $M>0$ so that the vanishing in Subsection~\ref{subsec:ranks}\textup{(\ref{rank:vanishing})} holds for all the cohomology sheaves of $E$ and $\mathbb D_AE$ at rational $x>M$. For such $x=a/b$, choose $\eta$ general for these finitely many sheaves and both complexes. Flatness of $[b]$ gives the spectral sequence
\begin{equation*}
 H^p\bigl(A,[b]^*H^q(E)\otimes L^{ab}\otimes P_\eta\bigr)
 \ \Longrightarrow\ \mathbb H^{p+q}(A,E_x).
\end{equation*}
Only the column $p=0$ can be nonzero on the second page. Thus $h^k_E(x)=h^0_{H^k(E)}(x)$. Applying the same argument to $\mathbb D_AE$ and using \eqref{eq:rank-identities} gives the negative tail. By continuity, for real $x$ we obtain
\begin{equation*}
 h^k_E(x)=
 \begin{cases}
 h^0_{H^k(E)}(x),&x>M,\\
 h^0_{H^{g-k}(\mathbb D_AE)}(-x),&x<-M.
 \end{cases}
\end{equation*}
Both expressions are convex by Lemma~\ref{lem:convexitat}.

Take $J=[-M-1,M+1]$ and an integer $n>M+1$. For the sheaves $\mathcal K',\mathcal K''$ and the polynomial $Q$ of Lemma~\ref{lem:descomposicio}, put $C_k=\max_J Q''\ge0$. By continuity, the identity
\begin{equation*}
 h^k_E(x)+\frac{C_k}{2}x^2
 =h^0_{\mathcal K'}(-x)+h^0_{\mathcal K''}(-x)
   +\left(\frac{C_k}{2}x^2-Q(x)\right)
\end{equation*}
holds throughout $J$. The first two terms on the right are convex by Lemma~\ref{lem:convexitat}, and the last has second derivative $C_k-Q''(x)\ge0$ on $J$. Hence the left-hand side is convex on $J$. It is also convex on $(-\infty,-M)$ and $(M,\infty)$ by the preceding formulas and $C_k\ge0$. These two intervals together with the interior of $J$ cover $\R$, so the local criterion \eqref{eq:nonnegative-distribution} gives convexity on $\R$.
\end{proof}

\begin{remark}[Coefficients of the polynomial pieces]\label{rem:coefficients}
If $h^k_F$ agrees with a polynomial $P$ on the rational points of an interval with nonempty interior, then $\deg P\le g$ and $g!P\in\Z[x]$. The degree bound follows from Subsection~\ref{subsec:ranks}\textup{(\ref{rank:germs})}. The interpolation argument of \cite[Lemma~6.1]{JiangPareschi:CohomologicalRankFunctions} works in every characteristic. For each sufficiently large integer $b$, the polynomial $b^{2g}P(z/b)$ takes integral values at $g+1$ consecutive integers by \eqref{eq:rank-definition}. Lagrange interpolation gives $g!\,b^{2g}P(z/b)\in\Z[z]$. Substituting $z=bx$ and taking two consecutive values of $b$ gives $g!P\in\Z[x]$ by coprimality.
\end{remark}

\begin{remark}\label{rem:direct}
On abelian surfaces over any field this gives a direct proof of Corollary~\ref{cor:piecewise-poly}. The one-sided formulas of Subsection~\ref{subsec:ranks}\textup{(\ref{rank:germs})} have degree at most two and coefficients in $\tfrac12\Z$ by Remark~\ref{rem:coefficients}. Proposition~\ref{prop:semiconvexitat} supplies semiconvexity. The two tails in its proof are polynomial by vanishing and the Euler characteristic identity \eqref{eq:rank-identities}. Theorem~\ref{thm:rigidity} now gives global finiteness.
\end{remark}

\end{document}